\documentclass[11pt, a4paper]{amsart}

\usepackage[utf8]{inputenc}

\usepackage[margin=3cm, top=4cm, bottom=3cm]{geometry}
  
\usepackage{amsmath,amssymb}
\usepackage{mathtools}
\usepackage{dsfont}
\usepackage{comment}

\usepackage{graphicx}

\usepackage{tikz}
\usetikzlibrary{
  cd,
  calc,
  positioning,
  fit,
  arrows,
  decorations.pathreplacing,
  decorations.markings,
  shapes.geometric,
  backgrounds,
  bending
}

\usepackage{newtxtext,newtxmath}

\usepackage{etoolbox}

\docsvlist{A,B,C,D,E,F,G,H,I,J,K,L,M,N,O,P,Q,R,S,T,U,V,W,X,Y,Z}

\docsvlist{N,Z,Q,C,R,F,A,W,M}

\docsvlist{A,B,C,D,E,F,G,H,I,J,K,L,M,N,O,P,Q,R,S,T,U,V,W,X,Y,Z,a,b,c,d,e,f,h,i,j,k,m,n,o,p,q,r,s,t,u,v,w,x,y,z}

\docsvlist{a,b,e,j,m,A,B,C,D,E,F,G,H,I,J,K,L,M,N,O,P,Q,R,S,T,U,V,W,X,Y,Z}

\docsvlist{atan,Aut,BS,CH,codim,coker,cov,deg,Diff,Ext,End,Fix,GMF,HH,HHH,Hom, Id, ind, Int,ker,Kh,lk, Mod,Mor,pr,red,SBim,sgn,Sym,Tor}

\docsvlist{M,S}

\docsvlist{a,q,t,h,g,i,j,k,A,R,Q,T,H,G,M}

\newcommand{\wt}[1]{\widetilde{#1}}
\newcommand{\ul}[1]{\underline{#1}}
\newcommand{\wh}[1]{\widehat{#1}}
\newcommand{\ol}[1]{\overline{#1}}
\newcommand{\slf}{\mathfrak{sl}}
\newcommand{\glf}{\mathfrak{gl}}
\newcommand{\ebr}{\}_{{\scriptscriptstyle{\sfR}}}}

\newcommand{\id}{\ensuremath{\mathds{1}}}

\newcommand{\WHF}{\widehat{HF}}

\DeclareMathOperator{\Kom}{K^{\mathtt{b}}}

\usepackage{amsthm}

\newtheorem{theorem}{Theorem}[section]
\newtheorem{proposition}[theorem]{Proposition}
\newtheorem{lemma}[theorem]{Lemma}
\newtheorem{corollary}[theorem]{Corollary}

\theoremstyle{definition}
\newtheorem{definition}[theorem]{Definition}

\newtheorem{convention}[theorem]{Convention}

\theoremstyle{remark}

\newtheorem{remark}[theorem]{Remark}

\newcommand{\defeq}{\vcentcolon=}

\usepackage{accents}
\newcommand{\ubar}[1]{\underline{#1}}

\newcommand{\ie}{i.e.~}

\usepackage[colorlinks=true, allcolors=blue]{hyperref}

\usepackage{csquotes}

\begin{document}


\title{HOMFLY-PT homology, positivity and applications via spectral sequence}

\author[M\, Borodzik]{Maciej Borodzik}
\address{Institute of Mathematics, University of Warsaw, Banacha 2, 02-096, Warsaw, Poland}
\email{mcboro@mimuw.edu.pl}

\author[N\, Manikandan]{Naageswaran Manikandan}
\address{Max Planck Institute for Mathematics in Bonn}
\email{manikandan@mpim-bonn.mpg.de}


\date{} 


\begin{abstract}
  We show that for braids satisfying some positivity conditions (e.g. positive, almost positive, strongly quasipositive of span at most 2), the triply graded Khovanov--Rozansky homology vanishes in homological degrees greater than $g_3+\ell-1$, where $g_3$ is the Seifert genus and $\ell$ is the number of components. By applying spectral sequences to $\slf_N$ homology and to hat Floer homology, we obtain restrictions on the support of $\slf_N$ and hat Floer homologies for these links.
\end{abstract}

\makeatletter
\@namedef{subjclassname@2020}{%
  \textup{2020} Mathematics Subject Classification}
\makeatother


\maketitle

\section{Introduction}

\subsection{Positivity of $\HHH$}
Let $L$ be a link. It is a classical result of Alexander that $L$ can be presented as the closure of a braid. We say that $L$ is \emph{braid positive} if $L$ can be represented by a positive braid. Roughly, $L$ is \emph{almost braid positive} if $L$ can be represented by a braid with precisely one negative crossing (see Definition~\ref{def:almost} for a precise statement). Recall also that $L$ is \emph{strongly quasipositive} if $L$ can be presented as a product of strongly quasipositive bands, where a strongly quasipositive band is the product
$\sigma_{i,j}\defeq \sigma_i\sigma_{i+1}\cdots\sigma_{j-1}\sigma_{j}\sigma_{j-1}^{-1}\cdots\sigma_i^{-1}$.

It is a classical statement that Khovanov homology of a braid positive link is supported in non-negative homological degrees, see \cite{Stosic_PositiveBraids} and references therein; moreover, for knots, the homology in homological degree $1$ is trivial. The result was significantly improved in \cite{KMMS_Khovanov_pos_fib} for positive  links. We continue this work by studying positivity results for triply graded homology. As triply graded homology can be defined using Rouquier complexes, cancellations among Rouquier complexes might imply positivity results. The first statement in this direction is the following.
\begin{theorem}[see Theorems~\ref{thm:strongly} and~\ref{thm:almost}]\label{thm:braid_intro}
  Suppose $L_\beta$ is the closure of a braid $\beta$ that is either almost positive or strongly quasipositive of span at most $2$.
  Then, $\HHH^{i,j,k}(L_\beta)=0$ for $k>g_3(L_\beta)+\ell-1$, where $k$ is the homological degree, $g_3$ is the Seifert genus and $\ell$ is the number of components of $L_\beta$.
\end{theorem}
Here, we say that a strongly quasipositive braid word has span at most $s$ if it is a product of strongly quasipositive bands $\sigma_{i,j}$
with $|j-i|<s$.
The statement of Theorem~\ref{thm:braid_intro} does not hold for arbitrary strongly quasipositive braids, see Section~\ref{sec:examples}.

For braid positive links we have the following statement, echoing the result of \cite{Stosic_PositiveBraids,KMMS_Khovanov_pos_fib}.
\begin{theorem}[see Theorem~\ref{thm:HHH_positivelinks}]\label{thm:positive_intro}
  The HOMFLY-PT homology $\HHH^{i,j,k}(L)$, where $i=\deg_\sfQ$, $j=\deg_\sfA$, $k=\deg_\sfT$ of a non-split braid positive link $L$ satisfies
\[
\HHH^{i,j,k}(L) \cong
\begin{cases}
    0 & \text{if } k > g_3(L)+\ell-1, \\
    \Q[x]\oplus\Q[x] & \text{if } k = g_3(L)+\ell-1,\\
    0 & \text{if } k = g_3(L)+\ell -2.
\end{cases}
\]
\end{theorem}
\subsection{Spectral sequences}
In \cite{Rasmussen}, Rasmussen constructed a spectral sequence from triply graded homology to $\slf_N$-homology, which for $N=2$ is Khovanov homology.
The restrictions of Theorems~\ref{thm:braid_intro} and~\ref{thm:positive_intro} propagate through the spectral sequences to provide the following result, see Theorem~\ref{thm:glN_main}.
\begin{theorem}\label{thm:slN_intro}
  Suppose $\beta$ is either an almost positive braid, or a strongly quasipositive braid of span at most $2$. Then, for any $N>0$,
  $H_N^{\slf}(L_\beta)^{h,g}=0$ whenever the homological degree $h$ is positive.
\end{theorem}
As a corollary, we show that if $\beta$ satisfies the assumptions of Theorem~\ref{thm:slN_intro}, then $\Kh(L_\beta)^{h,g}$ is
supported in non-negative homological gradings.

In \cite{BPRW}, the authors describe a way of passing from the triply graded homology to hat Floer homology. It is a two-step procedure. First,
one passes with a spectral sequence from the triply graded homology to the so-called $\glf_0$-homology, which is bigraded. Then, there is
another spectral sequence, from $\glf_0$-homology to $\WHF$. The bounds of Theorem~\ref{thm:braid_intro} provide the following bound
on the hat Floer homology; see Theorem~\ref{thm:hf0}.
\begin{theorem}\label{thm:HF_intro}
  Suppose $\beta\in B_m$ is either almost positive, or strongly quasipositive of span at most $2$, and $L_\beta$ is a knot. Then $\WHF(L_\beta)$ is supported
  in Maslov gradings at least $-2g_3(L_\beta)-(m-1)$. 
\end{theorem}
Theorem~\ref{thm:HF_intro} involves the number $m$ of strands of the braid. Therefore, its applicability seems to be somewhat limited.
The following result improves on Theorem~\ref{thm:HF_intro}; see Corollaries~\ref{cor:hf_positive} and~\ref{cor:hf_almost}.
\begin{theorem}\label{thm:hf_intro2}
  Suppose $\beta\in B_m$ is a positive braid whose closure is a knot $L_\beta$. Then, $\WHF(L_\beta)$ is supported in Maslov
  gradings at least $-2g_3(L_\beta)$. If $\beta$ is almost positive, then $\WHF(L_\beta)$ is supported in Maslov gradings at
  least $-2g_3(L_\beta)-2$.
\end{theorem}
The key tool for the improvement is the analog of \cite[Proposition 3.13]{BPRW}, stated as Lemma~\ref{lem:disconnected}. It shows the
following property of $\glf_0$ homology: if a word $\ubar{w}$ in the generators $\tau_i$ is disconnected (that is, some $\tau_k$ does not occur in it), and $\BS(\ubar{w})$ is the
associated Bott--Samelson bimodule, then the complex computing the $\glf_0$ homology of $\BS(\ubar{w})$ is contractible. This implies that if we compute
$\glf_0$-homology via the cube of resolutions, only vertices leading to connected $\ubar{w}$ will contribute to homology. For
sufficiently positive braids, see Theorem~\ref{thm:hf_1}, if $\ubar{w}$ is connected, then it sits in a larger Maslov grading. This
way, we prove Theorem~\ref{thm:hf_intro2}.
There is a slightly more general result, stated as Theorem~\ref{thm:hf_2}. The results are similar in spirit to, but
different from, the results of Cheng and Hedden \cite{ChengHedden}.

\subsection{Gradings}
One of the most difficult parts of the project is to reconcile grading conventions. Apart from the two major constructions of the triply graded homology: the original one via matrix factorizations \cite{KR2} and tangles \cite{Rasmussen} and the one by Soergel bimodules
\cite{Elias_Hogancamp_HOMFLYPThomologyTorusLinks,IntroSoergel,Khovanov_SoergeBimodules_KRhomology}, many authors use distinct grading conventions. Sometimes two conventions agree up to passing to the mirror link; sometimes there is an overall grading change; sometimes Hochschild homology is replaced by Hochschild cohomology. The seminal paper of Khovanov \cite{Khovanov_SoergeBimodules_KRhomology} forms a bridge between the two major approaches, but a careful analysis of gradings is needed, especially when it comes to proving positivity results. Also, different spectral sequences use different conventions.

We provide a detailed description of grading conventions. Our main reference is \cite{HogancampMellit}, with one exception: we use Hochschild homology and not cohomology, because that is the convention used in \cite{BPRW}, and the differential computing the spectral sequence to $\glf_0$ homology
is of primary importance in the argument. 

The convention of \cite{HogancampMellit} differs significantly from the convention of \cite{Rasmussen} used to construct the spectral sequence to $\slf_N$-homology. As we use
both spectral sequences, we provide a translation between the two major constructions in the appendix. While the result
was proved by Khovanov \cite{Khovanov_SoergeBimodules_KRhomology}, we provide an explanation of how grading conventions are translated.

\subsubsection*{Structure of the paper}
Section~\ref{sec:soerg} recalls basic constructions of Soergel bimodules and Rouquier complexes. We show cancellation results, which
are behind the proofs of Theorems~\ref{thm:almost} and~\ref{thm:strongly}. Section~\ref{sec:triply} defines triply graded homology. We
prove Theorems~\ref{thm:positive_intro}, \ref{thm:strongly} and~\ref{thm:almost}. Section~\ref{sec:spectral} recalls Rasmussen's spectral
sequence to $\slf_N$ homology. We use Theorem~\ref{thm:Gradingconvention} from the appendix to control the gradings and prove Theorem~\ref{thm:slN_intro}.
Section~\ref{sec:whf} uses the spectral sequence to $\glf_0$ homology and then from $\glf_0$ to $\WHF$.
Section~\ref{sec:examples} contains counterexamples to natural extensions of Theorems~\ref{thm:strongly} and~\ref{thm:glN_main} and of Corollary~\ref{cor:hf_positive}.

\emph{AI statement.}
The AI models were primarily used to determine the grading conventions across the literature and for proofreading, See Theorem~\ref{thm:Gradingconvention}. The AI also proposed the proofs of Theorems~\ref{thm:hf_1} and~\ref{thm:hf_2}, which played a significant role in strengthening the results for hat Floer homology obtained via spectral sequences. The AI produced a simpler version of our original counterexample, reducing it from a span of 5 to a counterexample with a span of 3 in Section~\ref{sec:examples}. The authors take full responsibility for the validity of the results.

\emph{Acknowledgments.} Both authors would like to thank Paula Tru\"ol for many fruitful discussions. The project was completed during the stay of M.~B. at the Max Planck Institute in Bonn; he wants to thank the institute for hospitality.
M.~B. was supported by the NCN grant OPUS 2024/53/B/ST1/03470. N.~M. would like to thank the Max Planck Institute for Mathematics in Bonn for its hospitality and financial support. N.~M. wishes to thank Emmanuel Wagner for clarifying the subtleties in the construction of the spectral sequences used here and for explaining the various grading conventions.

\section{Soergel bimodules}\label{sec:soerg}
\subsection{Definitions}\label{sub:soergel_definitions}
We briefly review the theory of Soergel bimodules. We use the notation and conventions of \cite{IntroSoergel}.

Consider the symmetric group $S_n$ for $n \geq 2$, the group of permutations of~$\{1, 2, \dots ,n\}$. 
We regard $S_n$ as a Coxeter group with Coxeter system $(W,S)$ of type~$A_{n-1}$,
where $W=S_n$, the generating set 
is~$S = \{\tau_1, \tau_2, \dots, \tau_{n-1}\}$, and the relations are
\begin{align*}
\tau_i^2 = \operatorname{id}, \quad \tau_i \tau_{i+1} \tau_i = \tau_{i+1} \tau_i \tau_{i+1}, \quad \tau_i \tau_j = \tau_j \tau_i \text{ for } |i-j| \geq 2.
\end{align*}
The generator $\tau_i$ corresponds to the adjacent transposition $(i, i + 1)$.
The associated Coxeter graph is the linear graph $A_{n-1}$ on $n-1$ vertices which are placed in a row, and where each vertex is joined by an unlabeled edge to its immediate neighbors. The Artin group associated with this graph is the braid group $B_n$ on $n$ strands. 
It has~$n-1$ generators $\sigma_1, \dots, \sigma_{n-1}$
and relations
\begin{align*}
\sigma_i \sigma_{i+1} \sigma_i = \sigma_{i+1} \sigma_{i} \sigma_{i+1} \quad \text{and} \quad \sigma_i \sigma_j = \sigma_j \sigma_i \quad \text{if } | i-j| \geq 2. 
\end{align*}

The group $S_n$ acts on $\R^n$ by permutation of the coordinates, so that $\tau_i$ is a simple reflection. The action can be defined
on $\Q^n$, as well, so henceforth we will be considering the action on $\Q^n$. On passing to $\Q[x_1,\dots,x_n]=\Sym(\Q^n)$,
we obtain the action of $S_n$ on 
\[
R \defeq \Q[x_1, \dots, x_n],\]
where $\tau_i$ interchanges $x_i$ and $x_{i+1}$. For any $i$, we write
\[
  R_i = R^{\tau_i} \defeq \Q[x_1,\dots, x_i x_{i+1}, x_i + x_{i+1},\dots, x_n]
\]
for the ring of invariants. 
More generally, if $s\in S_n$, we denote by $R^s$ the subring of polynomials that are invariant under $s$.

We think of $R$ and $R_i$ as graded rings.
\begin{convention}\label{conv:quantum}
We choose the grading on $R$ and $R_i$ by declaring $\deg_\sfQ x_i = 2$.
\end{convention}
\begin{remark}
    We denote this degree as the $\sfQ$-degree or quantum degree.
\end{remark}

An $R$-module $M$ is graded if it decomposes as a vector space as $\bigoplus M^j$ and multiplication by a homogeneous polynomial of degree $d$ (using Convention~\ref{conv:quantum}) takes $M^j$ to $M^{j+d}$. The same convention is used for modules over other graded rings. 
\begin{convention}\label{conv:Shift}
	We use the notation $M(k)$ for the module $M$ with a \emph{grading shift}, i.e. $M(k)^j=M^{k+j}$.
\end{convention}
\begin{remark}
	Since we are working with many different gradings, we prefer an alternative notation, $M(k)=\sfQ^{-k}M$.
\end{remark}

We have the following lemma, proved e.g. in \cite[Equation (4.12)]{IntroSoergel}
\begin{lemma}\label{lem:cancelling}
  Suppose $s\in S_n$ is a simple reflection.
  There is an isomorphism $R\cong R^s\oplus R^s(-2)$, where both sides are regarded as graded $R^s$-bimodules.
\end{lemma}

For $\tau_i \in S= \{\tau_1, \dots, \tau_{n-1}\}$, we let
\[B_i \defeq R \otimes_{R_i} R(1). \]
Each $B_i$ is a graded $R$-bimodule which is finitely generated both as a left and as a right $R$-module. 
An element in $B_i$ can be represented as $\sum_k f_k \otimes g_k$ for some $f_k, g_k \in R$. 
The following result is proved in \cite[Equation (4.35)]{IntroSoergel}.
\begin{lemma}\label{lem:isoB_i}
  There is an isomorphism $B_i\cong R(1)\oplus R(-1)$ as graded left $R$-modules.
\end{lemma}
An analogous isomorphism holds in the category of graded right $R$-modules but not as graded bimodules.

Another useful statement is the following, compare \cite[Section 4.7]{IntroSoergel}. 
\begin{lemma}\label{lem:simple}
  There is an isomorphism $B_i\otimes_R B_i\cong B_i(1)\oplus B_i(-1)$ of $R$-bimodules.
\end{lemma}
Since we will later need the explicit isomorphism, we include a short proof.
\begin{proof}
Since $R\cong R_i\oplus R_i(-2)$ as graded $R_i$-modules, we have
\begin{align*}
B_i\otimes_R B_i
&\cong R\otimes_{R_i}R\otimes_{R_i}R(2)\\
&\cong R\otimes_{R_i}
\left(R_i\oplus R_i(-2)\right)
\otimes_{R_i}R(2)\\
&\cong B_i(1)\oplus B_i(-1).
\end{align*}
\end{proof}

Let $\ubar{w}= (\tau_{i_1}, \tau_{i_2}, \dots, \tau_{i_k})$ be a word in the elements $\tau_i$. We write $|\ubar{w}|\defeq k$, and call it the
\emph{length} of $\ubar{w}$. We set
\[w = \tau_{i_1} \tau_{i_2} \dots \tau_{i_k} \in S_n.\]
\begin{definition}\label{def:BS}
  The \emph{Bott--Samelson bimodule} corresponding to $\ubar{w}$, denoted by $\BS(\ubar{w})$, is the graded $R$-bimodule given as the iterated tensor product of the bimodules $B_{i_j}$ defined above, \ie
  \[
    \BS(\ubar{w}) \defeq B_{i_1} \otimes B_{i_2} \otimes \dots \otimes B_{i_k}.
  \]
  By convention, if $\ubar{w}$ is the empty expression, then $\BS(\ubar{w}) = R$. 
\end{definition}

There is a canonical isomorphism
\begin{align*}
	\BS(\ubar{w}) = R \otimes_{R_{i_1}} R \otimes_{R_{i_2}} \cdots \otimes_{R_{i_k}} R(|\ubar{w}|).
\end{align*}

The following definition is taken from \cite[Definition 4.29]{IntroSoergel}.
\begin{definition}
  A \emph{Soergel bimodule} is a direct summand of a finite direct sum of grading shifts of Bott--Samelson bimodules.
\end{definition}
The category of Soergel bimodules is closed under tensor products. Any Soergel bimodule is free as a left $R$-module and free as a right $R$-module.

We can define the theory over the reduced ring. That is, we replace $R$ by the quotient $R_{\red}\defeq R/I$, where $I$ is the
ideal generated by $x_1+\dots+x_n$. The action
of $S_n$ preserves the hyperplane $x_1+\dots+x_n=0$, hence we can speak of $R_{\red}^i$, the ring of invariants. We define $B_{\red,i}=R_{\red}\otimes_{R_{\red}^i} R_{\red}(1)$ and carry over the same construction.

\subsection{Rouquier complexes}\label{sub:rouquier}
Let $B_i$ be the bimodule $R\otimes_{R_i} R(1)$. We define two bimodule maps
\[\mu\colon B_i(-1)\to R,\ \mu\colon 1\otimes 1\mapsto 1,\ \lambda\colon R\to B_i(1),\ \lambda\colon 1\mapsto 1\otimes (x_i-x_{i+1}) +(x_i-x_{i+1})\otimes 1.\]
We use these maps to define two complexes of $R$-bimodules.

\begin{definition}
  The complexes:
  \begin{align*}
    F_i&\colon \ \ B_i(-1)\xrightarrow{\mu} \ul{R}\\
    \ol{F}_i&\colon \ \ \ul{R}\xrightarrow{\lambda} B_i(1),\\
  \end{align*}
  where the underline denotes the term in homological degree $0$, are called \emph{elementary Rouquier complexes}.
\end{definition}
The complexes $F_i$ and $\ol{F}_i$ carry the second grading, called the \emph{homological grading}. We sometimes use the variable $\sfT$
to keep track of it. That is, if $C_*$ is a complex of $R$-bimodules, the complex $\sfT^kC_*$ is the shifted complex, \ie,
$\sfT^kC_j=C_{j-k}$.
\begin{lemma}[see e.g. \expandafter{\cite[Equation (19.35)]{IntroSoergel}}]
  The complex $F_i\otimes\ol{F}_i$ is chain homotopy equivalent to $R$, concentrated in homological degree $0$.
\end{lemma}

\begin{convention}\label{conv:rouquier}
To each braid generator $\sigma_i$, we associate the complex $F_i$. To $\sigma_i^{-1}$, we associate
the complex $\ol{F}_i$.
\end{convention}
\begin{remark}
  Some papers on Khovanov--Rozansky homology use the opposite, that is, they assign~$F_i$ to $\sigma_i^{-1}$ and $\ol{F}_i$ to $\sigma_i$,
  leading to the theory of the mirror.
\end{remark}
\begin{definition}
  Let $w$ be a braid word. The \emph{Rouquier complex} $\cF(w)$ is the complex obtained as the tensor product of the elementary
  Rouquier complexes associated to the letters of $w$ according to Convention~\ref{conv:rouquier}.
\end{definition}
It is useful to remember that $\cF(w)$ is an object of $\Kom(\SBim)$, the homotopy category of bounded complexes of Soergel bimodules.
Analogously, we can define $F_{\red,i}$, $\ol{F}_{\red,i}$ as the reduced complexes (over $R_{\red}$).

\subsection{Cancellation results}\label{sub:canc}
We will now prove two results simplifying the Rouquier complex. Eventually, the first one will lead to estimates for almost positive
links, while the second one will lead to results on strongly quasipositive links.

\begin{definition}\label{def:almost}
  A braid word $w$ is called \emph{almost positive} if there exists an index $i$ with the property that:
  \begin{itemize}
    \item if $j\neq i$, then $\sigma_j^{-1}$ does not occur in $w$ at all;
    \item $\sigma_i^{-1}$ occurs in $w$ precisely once, and $\sigma_i$ occurs in $w$ at least once.
  \end{itemize}
An almost negative braid word is defined similarly, with an obvious substitution of positive for negative and vice versa.
\end{definition}

\begin{proposition}\label{prop:almost_cancellation}
  Suppose $w$ is an almost positive braid word.
  Then, $\cF(w)$ is chain homotopy equivalent to a complex with all terms in non-positive homological grading.
\end{proposition}
\begin{proof}
  Recall that the elementary Rouquier complexes are given by $F_i=(B_i(-1)\xrightarrow{\mu} \ul{R})$ and $\ol{F}_i=(\ul{R}\xrightarrow{\lambda} B_i(1))$. On tensoring these complexes for different generators in $w$, we see that $\cF(w)_1=B_i(1)$, and $\cF(w)_k=0$ for $k>1$. Here, the subscript denotes
  the part in a given homological grading. The term $B_i(1)$ comes from the extremal term of the complex $\ol{F}_i$.

  We study the terms at grading $0$. They are of two types: either we choose the $0$-graded part of $\ol{F}_i$, leading to the summand
  $R\otimes\cdots\otimes R$. If we choose the $+1$-graded part of $\ol{F}_i$, we have to choose precisely one $(-1)$ term in another
  complex $F_j$. This shows that if $w$ is a product of positive Artin generators $\sigma_{j_1},\dots,\sigma_{j_k}$ (with $\sigma^{-1}_i$ entering
  in the middle), then $\cF(w)_0$ has summands $B_{j_s}\otimes B_i$ for each $s=1,\dots,k$. In particular, as at least one of the $j_s$
  is equal to $i$,  $\cF(w)_0$ has summand $B_i\otimes B_i$.

  The differential $\cF(w)_0\to\cF(w)_1$ restricted to this summand is the tensor product of differentials from particular elementary
  complexes. For the $B_i\otimes B_i$ summand, the differential is
  \begin{equation}\label{eq:from_product}
    B_i\otimes B_i \xrightarrow{\mu\otimes\id} R\otimes B_i(1)\cong B_i(1).
  \end{equation}

By Lemma~\ref{lem:simple}, the map
$$
B_i(1)\oplus B_i(-1)\longrightarrow B_i\otimes_R B_i
$$
is an isomorphism, where the two summand maps are given by
$$
B_i(1)\longrightarrow B_i\otimes_R B_i,
\quad
1\otimes 1\longmapsto
1\otimes 1\otimes 1,
$$
and
$$
B_i(-1)\longrightarrow B_i\otimes_R B_i,
\quad
1\otimes 1\longmapsto
1\otimes x_i\otimes 1-x_i\otimes 1\otimes 1.
$$
With that identification, since $(\mu\otimes\id)(1\otimes x_i\otimes 1-x_i\otimes 1\otimes 1)=0$, the map $\mu\otimes\id$ becomes the projection $B_i(1)\oplus B_i(-1)\to B_i(1)$. That is, the map~\eqref{eq:from_product} becomes
\[B_i(1)\oplus B_i(-1)\xrightarrow{\begin{pmatrix} \id & 0 \end{pmatrix}} B_i(1).\]

That is, $\cF(w)$ has a summand $B_i(1)\xrightarrow{\id} B_i(1)$, where the target is at homological degree $1$. Gaussian elimination (see e.g. \cite[Section 19.3]{IntroSoergel}) gives a chain homotopy equivalence with the complex where the summand is killed. 
As the summand was the only term in positive homological degree, we obtain the statement.
\end{proof}

\begin{proposition}\label{prop:almost_cancellation_negative}
  Suppose $w$ is an almost negative braid word.
  Then, $\cF(w)$ is chain homotopy equivalent to a complex with all terms in non-negative homological grading.
\end{proposition}

\begin{proof}
The proof follows the same approach as in Proposition~\ref{prop:almost_cancellation}, relying on the same properties of Soergel bimodules but using the inclusions instead of the projection maps.
\end{proof}

Another cancellation result leads to a local statement.
\begin{proposition}\label{prop:braid_three}
  The complex $F_3\defeq F_i\otimes F_{i+1}\otimes \ol{F}_i$ is chain homotopy equivalent to a complex with all terms in non-positive homological degree.
\end{proposition}
\begin{proof}
The complex for $F_3$ is the following.

\[
\begin{tikzpicture}[
    node distance=1.2cm and 2.5cm,
    every node/.style={inner sep=2pt}
]
    \node (A) {$B_iB_{i+1}(-2)$};

    \node (B1) [right=of A, yshift=1.2cm] {$B_{i+1}(-1)$};
    \node (B2) [right=of A] {$B_i(-1)$};
    \node (B3) [right=of A, yshift=-1.2cm] {$B_iB_{i+1}B_i(-1)$};

    \node (C1) [right=of B1, xshift=0.7cm] {$R$};
    \node (C2) [right=of B2, xshift=0.7cm] {$B_{i+1}B_i$};
    \node (C3) [right=of B3] {$(B_i)^2$};

    \node (D) [right=of C2] {$B_i(1)$};

    \draw[->] (A) -- (B1);
    \draw[->] (A) -- (B2);
    \draw[->] (A) -- (B3);

    \draw[->] (B1) -- (C1);
    \draw[->] (B1) -- (C2);
    \draw[->] (B2) -- (C1);
    \draw[->] (B2) -- (C3);
    \draw[->] (B3) -- (C2);
    \draw[->] (B3) -- (C3);

    \draw[->] (C1) -- (D);
    \draw[->] (C2) -- (D);
    \draw[->] (C3) -- node[midway, above] {$\delta$} (D);
\end{tikzpicture}
\]
Here, we are using a common convention that $B_iB_j$ denotes $B_i\otimes B_j$.
The map $\delta\colon B_i\otimes B_i\to B_i(1)$ is easily seen to be the map $\mu\otimes\id$. As in the proof of Proposition~\ref{prop:almost_cancellation}, we show that a summand $B_i(1)\xrightarrow{\id} B_i(1)$ splits off.
\end{proof}

\begin{proposition}\label{prop:braid_three_negative}
  The complex $\ol{F}_3\defeq F_i\otimes \ol{F}_{i+1}\otimes \ol{F}_i$ is chain homotopy equivalent to a complex with all terms in non-negative homological degree.
\end{proposition}

\begin{proof}
The proof follows the same approach as in Proposition~\ref{prop:braid_three}, relying on the same properties of Soergel bimodules but using the inclusions instead of the projection maps.
\end{proof}

\begin{corollary}\label{cor:lenght3}
  Suppose a braid word $w$ is a product of positive Artin generators and words $\sigma_i\sigma_{i+1}\sigma_i^{-1}$ (respectively, of negative Artin generators and words $\sigma_i\sigma^{-1}_{i+1}\sigma^{-1}_i$). Then,
  $\cF(w)$ is chain homotopy equivalent to a complex with terms only in non-positive (respectively non-negative) homological degrees.
\end{corollary}

\section{Triply graded homology} \label{sec:triply}

\subsection{Hochschild homology and cohomology}
We briefly recall the basic properties of Hochschild homology that will be used below. We refer to \cite[Section~9]{Weibel} for general background and to \cite[Section~21.6.2]{IntroSoergel} for a discussion in the context of the triply graded theory.
Let $R$ be a commutative unital $\Q$-algebra, and let $M$ be an $R$-bimodule. Let $R^e:=R\otimes_{\Q}R$ denote the enveloping algebra of $R$. Then, $M$ is an $R^e$-module, with $(a\otimes b)m \coloneq amb$.
The ring $R$ itself is an $R$-bimodule and can be given the structure of an $R^e$-module.
\begin{definition}

The \emph{Hochschild homology} and \emph{Hochschild cohomology} of $M$ are defined, respectively, by
$$
\HH_*(M)\defeq \Tor_*^{R^e}(R,M)
\quad\text{and}\quad
\HH^*(M)\defeq \Ext^*_{R^e}(R,M).
$$

Similarly, for a chain complex $\cC_*$ of $R$-bimodules, its \emph{Hochschild homology} and \emph{Hochschild cohomology} are defined, respectively, by
$$
\HH_*(\cC_*)\defeq \Tor_*^{R^e}(R,\cC_*)
\quad\text{and}\quad
\HH^*(\cC_*)\defeq \Ext^*_{R^e}(R,\cC_*).
$$
\end{definition}
In the setting considered below, $\cC_*$ will be the Rouquier complex associated to a braid word.

We recall briefly how to compute Hochschild homology. A standard procedure uses bar resolutions; however, in the case where $R$ is a polynomial ring (which applies to both the reduced and the unreduced case), this description can be simplified.

Let $R=\Q[x_1,\dots,x_n]$, so that we may identify $R^e=\Q[x_1,\dots,x_n,y_1,\dots,y_n]$, and let $M$ be an $R$-bimodule.
Let $V$ be an $n$-dimensional $\Q$-vector space with basis $v_1,\dots,v_n$. For each $i$, define operators
$$
\epsilon_i\colon \Lambda^kV\longrightarrow \Lambda^{k+1}V
\text{ and }
\delta_i\colon \Lambda^kV\longrightarrow \Lambda^{k-1}V
$$
as follows. The operator $\epsilon_i$ is given by
$\epsilon_i(w)=v_i\wedge w$, while $\delta_i$ is determined on monomials by setting $\delta_i(w)=0$ if $w$ does not contain $v_i$, and $\delta_i(v_i\wedge w)=w$ if $w$ does not contain $v_i$.

The following lemma is classical, see e.g. \cite{Weibel}.
\begin{lemma}\label{conv:hochshild}
The Hochschild homology $\HH_*(M)$ is computed by the homology of the complex
$$
\left(M\otimes \Lambda^*V,d_+\right),
\quad
d_+=\sum_i (x_i-y_i)\delta_i.
$$
\end{lemma}

Let $(\cC=\bigoplus_i\cC_i,\partial)$ be a chain complex of $R$-bimodules. Associated to $\cC$, consider the bicomplex
$$
\CH\defeq \cC\otimes\Lambda^*V,
$$
equipped with two differentials: the differential $\partial$ induced by that of $\cC$, and the Hochschild differential $d_+$ as above.

The complex $\CH$ is equipped with three gradings: the quantum grading $\sfQ$, the homological grading $\sfT$, induced by the homological grading on $\cC$, and the third grading, induced by the exterior degree on $\Lambda^*V$. We call it the \emph{Hochschild grading}. We use the formal variable $\sfA$ to keep track of this grading. Note that the differential $d_+$ reduces the Hochschild grading by $1$. For consistency, we assign the grading $\sfA\sfQ^2$ to each formal variable $v_i \in V$. 

\begin{convention}
We adopt the convention that our differential in the Hochschild complex is $d_+$,
that is, it decreases the Hochschild grading. The resulting complex computes Hochschild homology, and the triply graded HOMFLY-PT homology is computed using
Hochschild homology.

If we choose, instead of $d_+$, the differential $\sum_i (x_i-y_i)\epsilon_i$,
then the resulting complex computes Hochschild cohomology.

The two conventions are related by Koszul duality and therefore differ essentially only in the choice of grading conventions. We work with Hochschild homology, as this convention is more convenient for comparison with the spectral sequences in \cite{Rasmussen,BPRW}; see Section~\ref{sec:whf} below.
\end{convention}

\subsection{Triply graded homology}\label{sec:HOMFLY-PT_homology}
Let $\beta$ be a braid word, $\beta\in B_m$, where $B_m$ is the braid group on $m$ strands. 
Let $a(\beta)$ be the algebraic length of $\beta$, \ie, the difference between the number of positive and negative crossings of $\beta$.
Let $L_\beta$ be the braid closure of $\beta$, and write $\ell$ for the number of components. 

Consider the Rouquier complex $\cF(\beta)$ associated to $\beta$, and denote its differential by $\partial$. The associated bicomplex is
$$
\CH_*(\beta)\defeq \cF(\beta)\otimes\Lambda^*V,
$$
equipped with the differentials $\partial$ and $d_+$.

\begin{theorem}\cite{KR2,HogancampMellit}\label{thm:HOMFLYdefn}
The \emph{HOMFLY-PT homology} defined by
\[
\HHH(\beta) \coloneq \Sigma
H(H(\CH(\beta), d_+), \partial^*),
\]
where $$\Sigma \coloneq \sfQ^{-2m}\sfA^{-m} \left(\sfQ^{-4}\sfA^{-1}\sfT\right)^{\frac{a(\beta)+\ell-m}{2}},$$ is a invariant of the link represented by $L_{\beta}$.
\end{theorem}
\begin{remark}
	Hereafter, the star in $\partial^*$ indicates the induced differential on the homology
	of the complex.
\end{remark}

It is important to compare the grading shifts in the definition above with those used in \cite[Section~2.3.4]{HogancampMellit}. There, the normalization factor is
\[
(\sfQ^{-4}\sfA\sfT)^{\frac{a(\beta)+\ell-m}{2}},
\]
which at first appears to differ from our convention. The reason for this discrepancy is that \cite{HogancampMellit} uses Hochschild \emph{cohomology}, whereas our convention is formulated in terms of Hochschild \emph{homology}. The two normalizations are related by Koszul duality.

For \(R=\Q[x_1,\ldots,x_m]\), with \(\deg(x_i)=2\), graded Koszul self-duality yields
\[
\HH^j(M)\cong \sfQ^{-2m} \HH_{m-j}(M).
\]

Consequently, let
\[
\mathcal P_{\hom}(L;\sfQ,\sfA,\sfT)
\]
denote the Poincar\'e series of the invariant defined in Theorem~\ref{thm:HOMFLYdefn}, where \(\sfA\) records the Hochschild homological degree, and let
\[
\mathcal P_{\mathrm{HM}}(L;\sfQ,\sfA,\sfT)
\]
denote the Poincar\'e series of the invariant of \cite{HogancampMellit}, where \(\sfA\) records the Hochschild cohomological degree. Applying the above duality, together with the respective normalization shifts, gives
\[
\mathcal P_{\hom}(L;\sfQ,\sfA,\sfT)
=
\mathcal P_{\mathrm{HM}}(L;\sfQ,\sfA^{-1},\sfT).
\]
Thus, the two invariants contain the same triply graded information, with the change of variables \(\sfA\mapsto\sfA^{-1}\) accounting for the reversal between Hochschild homological and cohomological degrees.

For the unknot, \(R=\mathbb{Q}[x]\) and \(V\) is one-dimensional, so that
\[
\Lambda^\ast V=\operatorname{span}_{\mathbb Q}\{1,v\},
\quad
\deg(x)=\sfQ^2,
\quad
\deg(v)=\sfQ^2\sfA.
\]
Hence $\HH_\ast(R)\cong R\otimes\Lambda^\ast V$ has homogeneous basis \(x^k,x^kv\), of degrees
\[
\deg(x^k)=\sfQ^{2k},
\quad
\deg(x^kv)=\sfQ^{2k+2}\sfA,
\]
respectively. Consequently,
\[
\mathcal P\left(\HH_*(R);\sfQ,\sfA\right)
=
\frac{1+\sfA\sfQ^2}{1-\sfQ^2}.
\]
Since $m=\ell=1$ and $a(\beta)=0$, we have
\[
\frac{a(\beta)+\ell-m}{2}=0,
\]
so the normalization contributes precisely the factor
$\sfQ^{-2}\sfA^{-1}$. Hence
\[
\mathcal P_{\hom}(U;\sfQ,\sfA,\sfT)
=
\sfQ^{-2}\sfA^{-1}
\frac{1+\sfA\sfQ^2}{1-\sfQ^2}
=
\frac{1+\sfA^{-1}\sfQ^{-2}}{1-\sfQ^2}.
\]

\subsection{Triply graded homology for braid positive links}\label{sec:braidpositivelinks}

This section is dedicated to proving Theorem~\ref{thm:positive_intro}, whose statement we recall now.
\begin{theorem}\label{thm:HHH_positivelinks}
  The HOMFLY-PT homology $\HHH^{i,j,k}(L)$, where $i=\deg_\sfQ$, $j=\deg_\sfA$, $k=\deg_\sfT$ of a non-split braid positive link $L$ satisfies
\[
\HHH^{i,j,k}(L) \cong
\begin{cases}
    0 & \text{if } k > g_3(L)+\ell-1, \\
    \Q[x]\oplus\Q[x] & \text{if } k = g_3(L)+\ell-1,\\
    0 & \text{if } k = g_3(L)+\ell -2.
\end{cases}
\]
\end{theorem}

\begin{proof}
Let $\beta\in B_m$ be a positive braid word with $n$ generators. Consider the Rouquier complex $\cF(\beta)$. As it is the product of positive elementary complexes $F_i$, all terms at positive homological grading are zero. Also, the term at $0$-grading is $R$, while the term at grading $-1$ is a direct sum of copies of $B_j(-1)$, one for each occurrence of a letter $\sigma_j$ in $\beta$.

Suppose that $\beta$ contains two generators corresponding to crossings of the same pair of strands, and denote the corresponding index by $i$. Note that if $\beta$ does not contain some generator $\sigma_i$, then $L$ is a split link, contradicting the assumptions.

The two generators then contribute two copies of $B_i(-1)$ to the term in homological degree $-1$. 
Now we use the explicit computation of the differential done in Proposition~\ref{lem:mu_star} below. We obtain
\[
\HH(B_i(-1))\oplus \HH(B_i(-1))\xrightarrow{(\mu_*,-\mu_*)}\HH(R).
\]
The two maps $\mu_*$ are injective.
We may therefore apply the cancellation argument of \cite{Stosic_PositiveBraids}. An element $(x,y)\in \HH(B_i(-1))\oplus \HH(B_i(-1))$ is a cycle only if
\[
\mu_*(x)-\mu_*(y)=0.
\]
This implies $y=x$. Hence the two copies of $B_i$ contribute only through their diagonal copy. Repeating the same argument for every pair of generators between the same strands shows that all such copies are identified. Consequently, the calculation of $\HHH$ at homological grading $-1$ reduces to a braid word with exactly one generator between each pair of strands. In the situation under consideration, the closure of this braid is the unknot, whose homology at this grading vanishes.

We now consider degree $0$ terms. The relevant part of the Rouquier complex is 
\[\bigoplus B_i(-1)\xrightarrow{\oplus\mu_i}R\to 0.\]
To compute the degree zero term, we need to study the cokernel of this map after passing to Hochschild homology. All different copies of $B_i$ contribute the same to the cokernel, and it is computed using Corollary~\ref{cor:coker}.
\[
  \mathbf{\mu}_*\defeq \bigoplus_{i=1}^{m-1}(\mu_i)_*:
\bigoplus_{i=1}^{m-1}\HH(B_i)\longrightarrow\HH(R).
\]
To compute the cokernel, we may either calculate $\coker(\mu_*)$ directly using the description of $\mu_*$ in Corollary~\ref{cor:coker}, or observe that the same argument effectively reduces the setup again to considering a braid word containing exactly one generator for each pair of strands. The closure of this braid is the unknot, whose homology at this grading, unlike the earlier case, is $\Q[x]\oplus\Q[x]$, producing the desired result.

The proof is completed by applying the grading shift of Theorem~\ref{thm:HOMFLYdefn}. In fact, the relevant grading shift is by the $\sfT$-degree, which is equal to $\kappa=\frac12(a(\beta)+\ell-m)$. For positive braids, we have $\kappa = g_3(L) + \ell - 1$, by \cite{Rudolph_PositveisSQP}.
\end{proof}

\subsection{Grading bounds for strongly quasipositive and almost positive links} \label{sec:gradingbounds}
Recall that a quasipositive band in the braid group $B_m$ is the product 
\[\sigma_{i,j}\defeq \sigma_i\sigma_{i+1}\cdots\sigma_{j-1}\sigma_{j}\sigma_{j-1}^{-1}\cdots\sigma_i^{-1},\]
where $1\le i\le j\le m-1$, so that $\sigma_{i,i}=\sigma_i$. The \emph{span} of the band $\sigma_{i,j}$ is defined as $j+1-i$.

A \emph{strongly quasipositive braid} is a product of quasipositive bands. The \emph{span} of a strongly quasipositive braid is equal to the maximum of the spans of the quasipositive bands constituting it.
\begin{theorem}\label{thm:strongly}
  Suppose that $\beta$ is a strongly quasipositive braid word of span at most $2$. Then, $\HHH^{i,j,k}(L_\beta)=0$ for $k>g_3(L_\beta)+\ell-1$.
\end{theorem}
\begin{proof}
  A braid word $\beta$ with span at most $2$ is composed of quasipositive bands of spans $1$ and $2$, namely $\sigma_i$ and $\sigma_i\sigma_{i+1}\sigma_i^{-1}$.
  The Rouquier complex $\cF(\beta)$ is a product of complexes $F_i$ and $F_i\otimes F_{i+1}\otimes \ol{F}_{i}$. The Rouquier complex $F_i$ is non-zero only in non-positive gradings. By Proposition~\ref{prop:braid_three}, $F_i\otimes F_{i+1}\otimes \ol{F}_{i}$ is homotopy equivalent to a complex that is non-zero in non-positive gradings. Hence, up to chain homotopy, we may assume that $\cF(\beta)$ is supported in non-positive gradings.

  The same applies after passing to Hochschild homology: $H_*(\cF(\beta)\otimes\Lambda^*V,d_+)$ is a chain complex (with the differential induced from the differential in the Rouquier complex) with only non-positive terms. The grading shift on the $\sfT$-side is $\frac12(a(\beta)+\ell-m)$, which for strongly quasipositive braids equals $g_3(L_\beta)+\ell-1$, by \cite{Rudolph_QPandSliceness}.
\end{proof}
We can now use Proposition~\ref{prop:almost_cancellation} to study almost positive braids.
\begin{theorem}\label{thm:almost}
  Suppose $\beta$ is an almost positive braid. Then, $\HHH^{i,j,k}(L_\beta)=0$ for $k>g_3(L_\beta)+\ell-1$.
\end{theorem}
\begin{proof}
  Proposition~\ref{prop:almost_cancellation} implies that $\cF(\beta)$ is supported on non-positive homological gradings. Therefore,
$H_*(\cF(\beta)\otimes\Lambda^*V,d_+)$ is a complex supported on non-positive homological grading. The homological grading shift
is $g\defeq \frac12(a(\beta)+\ell-m)$. We claim that $g=g_3(L_\beta)+\ell-1$.

This result is well-known to the experts, we give a quick proof. First,
assume that $\beta$ contains $\sigma_s^{-1}$. By Definition~\ref{def:almost},
it contains at least one appearance of $\sigma_s$. On conjugating $\beta$
by a positive braid word, we may and will assume that $\sigma_s$ precedes
$\sigma_s^{-1}$. Then, a part of $\beta$ looks like $\sigma_s\sigma_{m_1}\cdots\sigma_{m_r}\sigma_s^{-1}$. By inserting $\sigma_{s}^{-1}\sigma_s$ between the $\sigma_{m_j}$,
we obtain that $\beta$ is quasipositive.

The slice-Bennequin inequality of Rudolph \cite{Rudolph_QPandSliceness} implies
that $\chi_4(L_\beta)=m-a(\beta)$, where $\chi_4$ is the maximal Euler characteristic
of a smooth surface in the four-ball cobounding $L_\beta$. Hence, $\chi(L_\beta)\le m-a(\beta)$. An explicit construction of a Seifert surface from $\beta$, shows
that $\chi(L_\beta)=m-a(\beta)$, which is the claimed equality.
\end{proof}

\subsection{Computation of  the differential}\label{sub:computation}
We now prove a result that was used in the proof of Theorem~\ref{thm:HHH_positivelinks}.
Let $\mu\colon B_i(-1)\to R$ be the multiplication map as in Subsection~\ref{sub:rouquier} above. Write $H_1\defeq \HH(B_i)$, which is the homology of $(B_i\otimes \Lambda^*V,d_+)$, and
$H_2\defeq \HH(R)=R\otimes\Lambda^*V$. There is an induced map $\mu_*\colon H_1\to H_2$.

\begin{proposition}\label{lem:mu_star}
  The map $\mu_*$ is a monomorphism.
\end{proposition}
\begin{proof}
  We change the basis of $V$ by declaring $\alpha=v_i-v_{i+1}$, $\theta=v_i+v_{i+1}$, and other $v$-variables remain fixed.
  Set $V'$ to be the subspace spanned by $v_1,\dots,v_{i-1},\theta,v_{i+2},\dots,v_n$, and $V_0$ be the space spanned by $\alpha$,
  so that $\Lambda^*V=\Lambda^*V_0\otimes\Lambda^*V'$.

  Set $\kappa=x_i\otimes 1-1\otimes x_{i+1}\in B_i(-1)$. We claim that
  \begin{equation}\label{eq:H1}
    H_1\cong \Lambda^*V'\otimes(R\oplus R),
  \end{equation}
  where the generators are $\alpha\kappa$ and $1\otimes 1$. To see this, write $u_j=x_j-y_j$, so that $d_+=\sum u_j\delta_j$. Notice that if $j\neq i,i+1$, then $x_j\in R^{\tau_i}$, so $u_j=0$ in $B_i$. Also $x_i+x_{i+1}$ is $\tau_i$-invariant, hence $u_i+u_{i+1}=0$ in $B_i$.
  Write $u=u_i$. The differential in the complex $B_i\otimes\Lambda^*V$ reduces to
  \[d_+=u_i\delta_i+u_{i+1}\delta_{i+1}=u(\delta_i-\delta_{i+1})=2u\delta_\alpha,\]
  where $\delta_\alpha$ is the contraction with respect to $\alpha$. It follows that $H_1\cong\Lambda^*V'\otimes(\alpha\ker(u)\oplus \coker(u))$.
  The claim follows from elementary calculations that $\kappa$ spans $\ker(u)$ and $1\otimes 1$ spans $\coker (u)$.

  Note that by direct calculations
  \begin{equation}\label{eq:H2}
    H_2=\Lambda^*V'\otimes(R\alpha\oplus R).
  \end{equation}

  From \eqref{eq:H1} and \eqref{eq:H2}, we deduce that the induced map on the $\alpha$-side is $\mu_*(\kappa)=x_i-x_{i+1}$, while on the $1$-side is $\mu_*(1\otimes 1)=1$. In particular, $\mu_*$ is a monomorphism.
\end{proof}
\begin{corollary}\label{cor:coker}
  The cokernel of $\mu_*$ is given by $\Lambda^*V'\otimes \alpha R/(x_i-x_{i+1})$.
\end{corollary}

\section{Spectral sequence to $\slf_N$ homology and Khovanov}\label{sec:spectral}

In this section, we apply the obstruction developed in Sections~\ref{sec:braidpositivelinks} and \ref{sec:gradingbounds} to recover, via Rasmussen's spectral sequences, new homological bounds on the $\slf_N$ homology of almost braid positive and strongly quasipositive links.

We follow the definition of unreduced $\slf_N$ homology $H_N$ given in \cite{Rasmussen}. The gradings within the spectral sequence are detailed in \cite{Rasmussen}, and we rely on that discussion.

In \cite{KR2}, Khovanov--Rozansky introduced the HOMFLY-PT homology via matrix
factorizations. Rasmussen used their construction to define spectral sequences
to $\slf_N$ homology. The construction of \cite{KR2,Rasmussen}
is triply graded with gradings $(\sfi,\sfj,\sfk)$, referred to as the quantum, horizontal, and vertical gradings, respectively, following the conventions of \cite{Rasmussen}.

More precisely, the construction associates to the braid closure $L_{\beta}$, a bicomplex $(\widetilde{C}(L_{\beta}),d_+,d_v)$ whose iterated homology, together with the appropriate grading shift,
defines the unreduced HOMFLY-PT homology.   The polynomial variables have degree $(2,0,0)$, while the differentials $d_+$ and $d_v$ have degrees $(2,2,0)$ and $(0,0,2)$, respectively. By Theorem~\ref{thm:Gradingconvention}, Rasmussen's grading convention is related to ours by
\begin{equation}\label{eq:rasmussen}
(\sfi,\sfj,\sfk)
=
(\deg_\sfQ-2\deg_\sfA+\ell,\,
-2\deg_\sfA-\ell,\,
2\deg_\sfT-\ell),
\end{equation}
where $\ell$ denotes the number of components of $L_\beta$.

The complex $\widetilde{C}(L_{\beta})$ is further equipped with a differential $d_-$, which anticommutes with $d_+$ and acts in the opposite direction. This induces a differential on $H(\widetilde{C}(L_{\beta}),d_+)$ that anticommutes with the differential induced by $d_v$, so that $H(\widetilde{C}(L_{\beta}),d_+)$ becomes a bicomplex with total differential $d_-^*+d_v^*$, where the star denotes the induced differential. 
The differential $d_-$ has degree $(2N,-2,0)$. Consequently, both $d_-$ and $d_v$ preserve the quantum grading
\[
\deg_\sfG=\sfi+N\sfj,
\]
and increase the homological grading
\[
\deg_\sfH=\frac{\sfk-\sfj}{2}
\]
by one. Thus, the total differential $d_-^*+d_v^*$ has bidegree $(0,1)$ with respect to $(\deg_\sfG,\deg_\sfH)$. Under these gradings, the normalization shift $\{-a(\beta)+m,\;a(\beta)+m,\;a(\beta)-m\ebr$ in the definition of unreduced HOMFLY-PT homology induces $(\deg_\sfG,\deg_\sfH)$ shifts $\left\{(N-1)a(\beta)+(N+1)m,\,-m\right\ebr$.
We explain the notation $\{x,y,z\ebr$ used above in Convention~\ref{conv:Rasmussen_Shift}.
We obtain the following definition.

\begin{definition}\label{def:slnHomology}
The \emph{unreduced $\slf_N$ homology} of the closure $L_{\beta}$ is defined as the bigraded homology
\[
H_N(L_{\beta})
\coloneq \Sigma_N
H\left(H(\widetilde{C}(L_{\beta}),d_+),d_-^*+d_v^*\right).
\]
where $\Sigma_N \coloneq \sfH^{-m} \sfG^{(N-1)a(\beta)+(N+1)m}$. 
\end{definition}

\begin{theorem}\cite[Theorem~2.16 and Section~5.2]{Rasmussen}
The unreduced $\slf_N$ homology is an invariant of the link $L_\beta$. Moreover, the spectral sequence associated with the bicomplex has the unreduced HOMFLY-PT homology as its first homology page and converges to the unreduced $\slf_N$ homology.
\end{theorem}

We can now prove the following auxiliary result.
\begin{proposition}\label{prop:shift}
  Let $\beta\in B_m$ be a braid word such that $H_*(H_*(\cF(\beta)\otimes\Lambda^*V,d_+),\partial^*)$ is supported in the non-positive $\sfT$-grading.
  Then, $H_N^{\slf}(L_\beta)$ is supported in the non-positive $\sfH$-grading.
\end{proposition}
\begin{proof}
By construction, the $\sfA$-grading of $\cF(\beta)\otimes\Lambda^*V$ lies between $0$ and $m$. It follows from Theorem~\ref{thm:Gradingconvention} 
that the complex $\widetilde{C}(L_\beta)$ is supported in non-positive vertical gradings, while its horizontal grading ranges from $-2m$ to $0$. 
Thus, the $\sfH$-grading of the unreduced $\slf_N$ complex, defined as $\frac12(\sfk-\sfj)$, lies between $\frac12\sfk$ and $\frac12\sfk+m$, where $\sfk\le 0$. Since the normalization $\Sigma_N$ in Definition~\ref{def:slnHomology} shifts the $\sfH$-grading by $-m$, the normalized homology is supported in non-positive $\sfH$-degrees, as required.
\end{proof}

We obtain now Theorem~\ref{thm:slN_intro} from the introduction.
\begin{theorem}\label{thm:glN_main}
  Suppose $\beta$ is either an almost positive braid, or a strongly quasipositive braid of span at most $2$. Then, for any $N>0$, $H_N^{\slf}(L_\beta)^{h,g}=0$ whenever $h>0$.
\end{theorem}
\begin{proof}
  In both cases, Theorem~\ref{thm:almost}, respectively Theorem~\ref{thm:strongly}, shows that the unnormalized triply graded homology
$H_*(H_*(\cF(\beta)\otimes\Lambda^*V,d_+),\partial^*)$
is supported in the non-positive $\sfT$-degrees. We conclude by Proposition~\ref{prop:shift}.
\end{proof}

To pass to Khovanov homology, we note the following relation between $\Kh$ and $H_N^{\slf}$ for $N=2$.
\begin{proposition}\label{prop:khovanov}
  There is an isomorphism $H_2^{\slf}(L_\beta)^{h,g}\cong \Kh^{h,-g}(L^!_{\beta})$, where we use $\Kh$ with $\Q$ coefficient ring and $L^!$ denotes the mirror.
\end{proposition}
Proposition~\ref{prop:khovanov} was observed in \cite[page 10]{KR1}, see also \cite[Section 2]{ManolescuN}.
As mirroring changes both gradings, we immediately obtain the following result.
\begin{proposition}\label{prop:almost_khovanov}
  Suppose $\beta$ is either an almost positive braid, or a strongly quasipositive braid of span at most $2$. Then, $\Kh(L_\beta)^{h,g}=0$ whenever $h<0$.
\end{proposition}

\section{Spectral sequences to $H_{\glf_0}$ and then to $\WHF$}\label{sec:whf}
\subsection{More on gradings and reductions}
Another spectral sequence leads from HOMFLY-PT homology to $\glf_0$-homology and then to $\WHF$. It works in the reduced theory, which we now recall. 
The reduction is done similarly to \cite[Section 3.2]{BPRW}.

Choose one variable among $x_1,\dots,x_m$. The choice can be interpreted as choosing a base point on $\beta$. We will always assume that this variable is $x_1$. Put $\theta=v_1+\dots+v_m$. On every Soergel bimodule we have $\sum_i x_i=\sum_i y_i$, because $\sum_i x_i$ is invariant under all $\tau_j$. Hence $d_+\theta=\sum_i(x_i-y_i)=0$. Let $V'$ be the subspace of $V$ spanned by $v_2',\dots,v_m'$, where $v_i'=v_i-\frac1m\theta$; it is the subspace spanned by the differences $v_i-v_1$, and $V=\Q\theta\oplus V'$.
Write $\delta'_i$ and $\epsilon_i'$ for the maps $\delta_i$ and $\epsilon_i$ in the basis $\theta,v_2',\dots,v_m'$. Note that $d_+v'_i=x_i-y_i$.

We write $R'=R/(x_1)$ and for an $R$-bimodule $M$ we put $M'\defeq M/x_1M$, which is naturally an $(R',R')$-bimodule. Define
\begin{equation}\label{eq:dpp}
d'_+=\sum_{i\ge 2}(x_i-y_i)\delta'_i,
\end{equation}
which is the restriction of $d_+$ to $\Lambda^*V'$.

For a braid $\beta$, we consider its Rouquier complex $\cF'(\beta)\defeq\cF(\beta)'$ of modules where the variable $x_1$ is killed. We write $\cF'(\beta)\otimes\Lambda^*V'$ for the reduced bicomplex: the differentials are $\partial$ and $d'_+$.
\begin{definition}
  The homology groups $H_*(H_*(\cF'(\beta)\otimes\Lambda^*V',d'_+),\partial^*)$ shifted by $\Sigma_{\red}\defeq\sfQ^{2}\sfA\Sigma$ are called the \emph{reduced} triply graded homology.
\end{definition}
The factor $\sfQ^2\sfA$ accounts for the fact that $V'$ has one generator fewer than $V$ (compare the factor $\sfQ^{-2m}\sfA^{-m}$ in Theorem~\ref{thm:HOMFLYdefn}); with this choice the reduced homology of the unknot is $\Q$ in degree $(0,0,0)$. In the gradings of \cite{Rasmussen}, the shift $\Sigma_{\red}$ is $\{-a(\beta)-\ell+m,a(\beta)+\ell+m-2,a(\beta)+\ell-m\ebr$, which differs from the shift $\{-a(\beta)+m-1,a(\beta)+m-1,a(\beta)-m+1\ebr$ used in \cite{Rasmussen} for the reduced homology by $\{1-\ell,\ell-1,\ell-1\ebr$. Therefore, the reduced homology defined above is related to the reduced homology of \cite{Rasmussen} by \eqref{eq:rasmussen} with $\ell$ replaced by $\ell-1$; for knots
\begin{equation}\label{eq:rasmussen_red}
(\sfi,\sfj,\sfk)=(\deg_\sfQ-2\deg_\sfA,-2\deg_\sfA,2\deg_\sfT).
\end{equation}
It is proved in \cite{Rasmussen} that the definition is a link invariant. Note that Theorems~\ref{thm:almost} and~\ref{thm:strongly} hold for the reduced theory as well as for the unreduced one.

\smallskip
Before we introduce $\glf_0$-homology, we recall that \cite{BPRW} uses yet another convention for grading. The degrees are $\sfq,\sfa,\sft$ with a translation to Rasmussen's convention explained in \cite[Remark 3.3]{BPRW}. By combining that remark with \eqref{eq:rasmussen_red}, we obtain that for the reduced homology of a knot we have
\begin{equation}\label{eq:sfaqt}
(\sfa,\sfq,\sft)=(2\deg_\sfA,\deg_\sfQ-2\deg_\sfA,\deg_\sfT-\deg_\sfA).
\end{equation}

\subsection{$H^{\glf_0}$ and spectral sequences}
We are now ready to define the $d_0$ differential, which will eventually lead to the $\glf_0$-homology. In \cite[Appendix B]{RobertWagnerSymmetric} it was described as a derivation. In \cite{BPRW} a simpler definition was found.
Let $\cF'(\beta)\otimes\Lambda^*V'$ be the reduced bicomplex. Define
\begin{equation}\label{eq:d0p}
d_0 = \sum_{i\ge 2}\delta'_i.
\end{equation}
Note that $\delta'_i$ decreases the $\sfA$-grading, so $d_0$ goes in the same direction as $d'_+=\sum (x_i-y_i)\delta'_i$, unlike the $d_-$ differential, which goes backwards as compared to the Hochschild differential. In \cite{BPRW}, the differential $d_0$ takes the value $1$ on each of the differences $v_i-v_1$; this is $\frac1m$ times our $d_0$, so the two definitions lead to isomorphic complexes.

The following homology groups were defined in \cite{RobertWagnerAlexander,RobertWagnerSymmetric}.
\begin{definition}\label{def:gl0}
  The unnormalized $\glf_0$-homology is the homology $H_*(H_*(\cF'(\beta)\otimes\Lambda^*V',d'_+),\partial^*+d_0^*)$, where the star   denotes the induced differential. The $\glf_0$-homology is the unnormalized homology with the grading shift
  $\Sigma_0\defeq \sfq^{m-1-a(\beta)}\sft^{a(\beta)}$, where the gradings $\sfq$ and $\sft$ of the unnormalized homology are computed via \eqref{eq:sfaqt}. For a knot, $\Sigma_0$ is the image of $\Sigma_{\red}$ under \eqref{eq:sfaqt}.
\end{definition}
\begin{remark}
  The choice of gradings $\sfa,\sfq,\sft$ is such that $\partial^*,d_0^*$ both preserve the $\sfq$-grading and increase the $\sft$-grading
  by one. The $\sfa$-grading does not survive in the $\glf_0$ theory.
\end{remark}
The following result is proved in \cite[Section 3.5]{BPRW}.
\begin{proposition}
  There is a spectral sequence from the reduced triply graded homology to the $\glf_0$-homology. The differential on the $r$-th
  page of the spectral sequence has degree $\sfQ^{-2r}\sfA^{-r}\sfT^{1-r}$. It increases the $\sft$ grading by $1$ and preserves the $\sfq$-grading.
\end{proposition}

As a consequence, we obtain the following bound.
\begin{proposition}\label{prop:gl0_bound}
  Suppose $\beta\in B_m$ is either an almost positive braid, or a strongly quasipositive braid of span at most $2$, and $L_\beta$ is a knot. Then the reduced triply graded homology of $L_\beta$, and hence also $H^{\glf_0}(L_\beta)$, is supported in $\sft$-gradings at most $a(\beta)=2g_3(L_\beta)+m-1$.
\end{proposition}
\begin{proof}
  By Theorem~\ref{thm:almost} or Theorem~\ref{thm:strongly}, the unnormalized reduced triply graded homology is supported in non-positive $\sfT$-gradings. Its $\sfA$-grading is between $0$ and $m-1$ by the construction. Hence, by \eqref{eq:sfaqt}, it is supported in non-positive $\sft$-gradings. The shift $\Sigma_0$ raises the $\sft$-grading by $a(\beta)$. The $\glf_0$-homology is a subquotient of the reduced triply graded homology, compatibly with the $\sft$-grading. Finally, $a(\beta)=2g_3(L_\beta)+m-1$ was shown in the proofs of Theorems~\ref{thm:almost} and~\ref{thm:strongly}.
\end{proof}

\subsection{Recovering $\WHF$}
In \cite{BPRW}, there is another spectral sequence, from the so-called Gilmore complex \cite{Gilmore} to the hat Floer theory.
We do not recall the construction of the Gilmore complex; we content ourselves with specifying its applications. 
The following result is \cite[Theorem C]{BPRW}.

\begin{theorem}\label{thm:gilmore}
  Suppose $\beta$ represents a knot.
  There is a spectral sequence from the Gilmore complex to $\WHF(L_\beta)$, converging after finitely many steps. The first
  page of the spectral sequence is $H^{\glf_0}$.
\end{theorem}
While it is not explicitly stated in the theorem, \cite[Section 5.5]{BPRW} shows that the spectral sequence preserves both gradings. Indeed, the Gilmore complex is defined as a complex with coefficients in $\Z[q,q^{-1}]$ and the spectral sequence is the Bockstein spectral sequence
on coefficients.
Also, the Alexander and the Maslov gradings of $\WHF$ are related to $\sfq$ and $\sft$ by the following formulae \cite[Equations~(32) and (33)]{BPRW}:
\[\sfq = -2\wh{\sfA},\ \ \sft = 2\wh{\sfA}-\wh{\sfM}.\]
Composing with the symmetry of $\WHF$, which replaces $(\wh{\sfA},\wh{\sfM})$ by $(-\wh{\sfA},\wh{\sfM}-2\wh{\sfA})$, we may equally well use $\sfq=2\wh{\sfA}$, $\sft=-\wh{\sfM}$.
That is, by \eqref{eq:sfaqt},
\begin{equation}\label{eq:AlexanderMaslov}
  \wh{\sfA}=\frac12\deg_\sfQ-\deg_\sfA,\ \wh{\sfM}=\deg_\sfA-\deg_\sfT.
\end{equation}
Here, we use hats over $\sfA$ and $\sfM$ to distinguish these variables from the variables in the triply graded theory.
The latter equation allows us to prove an analog of Theorem~\ref{thm:glN_main}; see Theorem~\ref{thm:HF_intro}.
\begin{theorem}\label{thm:hf0}
  Suppose $\beta\in B_m$ is either almost positive, or strongly quasipositive of span at most $2$, and $L_\beta$ is a knot. Then $\WHF(L_\beta)$ is supported
  in Maslov gradings at least $-2g_3(L_\beta)-(m-1)$. 
\end{theorem}
\begin{proof}
  By Proposition~\ref{prop:gl0_bound}, the $\glf_0$-homology is supported in $\sft$-gradings at most $2g_3(L_\beta)+m-1$. The spectral sequence of Theorem~\ref{thm:gilmore} preserves the $\sft$-grading, so the same holds for $\WHF(L_\beta)$. By \eqref{eq:AlexanderMaslov} and \eqref{eq:sfaqt}, $\wh{\sfM}=-\sft$.
\end{proof}
The estimate of Theorem~\ref{thm:hf0} can be improved for positive and almost positive braids, but in general, not for strongly quasipositive braids.
The key tool for the improvement is the computation of $\glf_0$ homology for a single bimodule. To this end, consider a word $\ubar{w}=(\tau_{i_1},\dots,\tau_{i_s})$ in $\tau_1,\dots,\tau_{m-1}$, where we recall that $\tau_i$ are the simple reflections of $S_m$ as in Section~\ref{sub:soergel_definitions} above. With that word, we associate the Bott--Samelson bimodule of Definition~\ref{def:BS},
\[\BS(\ubar{w})=B_{i_1}\otimes_R B_{i_2}\otimes_R\dots\otimes_R B_{i_s}.\]
The following result expands on the argument
of \cite[Proof of Proposition 3.13]{BPRW}.
\begin{lemma}\label{lem:disconnected}
  Suppose there is an index $k$ such that $\tau_k$ does not
  occur in the word $\ubar{w}$. Then the complex
  \[\left(H_*(\BS(\ubar{w})'\otimes\Lambda^*V',d'_+),\,d_0^*\right)\]
  is contractible.
\end{lemma}
\begin{proof}
  Set $f=x_{k+1}+\dots+x_m$. Then, each $\tau_i$ different from $\tau_{k}$ fixes $f$. That is, $f\otimes 1=1\otimes f$ in $B_i$ for all $i\neq k$. Hence, in $\BS(\ubar{w})$, multiplying by $f$ from the left and from the right gives the same result. Put differently, $\sum_{j=k+1}^m (x_j-y_j)=0$ in $\BS(\ubar{w})$: here we use the variables $x_j,y_j$ of $R^e$. The same holds in the reduced bimodule $\BS(\ubar{w})'$.

  Now, define $h=\frac{1}{m-k}(v'_{k+1}+\dots+v'_m)\in V'$; note that $k+1\ge 2$. By \eqref{eq:dpp}, we have
  $d'_+(h)=\frac{1}{m-k}\sum_{j=k+1}^m(x_j-y_j)$, so
  \begin{equation}\label{eq:dpph}
    d_+'(h)=0.
  \end{equation}
  On the other hand, \eqref{eq:d0p} implies that
  \begin{equation}\label{eq:d0ph}
    d_0(h)=1.
  \end{equation}
  Define $H\colon \BS(\ubar{w})'\otimes\Lambda^*V'\to\BS(\ubar{w})'\otimes\Lambda^*V'$ by
  \[H(z)=h\wedge z.\]
  Recall that $d'_+$ and $d_0$ are sums of contractions, so they satisfy the Leibniz rule $d(x\wedge y)=d(x)\wedge y+(-1)^{|x|}x\wedge d(y)$, where $|x|$ is the exterior degree of $x$.
  By \eqref{eq:dpph}, we get $d'_+(h\wedge z)=-h\wedge d'_+(z)$, that is, $H$ anticommutes with $d'_+$. 
  Therefore, $H$ descends to a map on $H_*(\BS(\ubar{w})'\otimes\Lambda^*V',d_+')$. We denote it by the same letter.

  Also,
  \[d_0\circ H(z)+H\circ d_0(z)=d_0(h\wedge z)+h\wedge d_0(z)=
   d_0(h)\, z=z,\]
   where we have used the Leibniz rule for $d_0$ and \eqref{eq:d0ph}. Hence,
   $d_0\circ H+H\circ d_0$ is the identity. That is, $H$ is a contracting homotopy of the complex
   \[(H_*(\BS(\ubar{w})'\otimes\Lambda^*V',d_+'),d_0^*).\]
   This completes the proof.
\end{proof}

We use Lemma~\ref{lem:disconnected} for improving on
Theorem~\ref{thm:hf0}.

\begin{theorem}\label{thm:hf_1}
  Let $\beta\in B_m$ be a braid word such that the closure $L_\beta$ of $\beta$ is a knot. Let $n_+(\beta)$ and $n_-(\beta)$ be the numbers of positive and negative letters of $\beta$, and let $u_-(\beta)$ be the number of indices $j\in\{1,\dots,m-1\}$ such that
  $\sigma_j^{-1}$ does not occur in $\beta$. Then,
  $\WHF(L_\beta)$ is supported in Maslov gradings
  \[\wh{\sfM}\ge u_-(\beta)-n_+(\beta).\]
\end{theorem}
\begin{proof}
  Consider the complex in Definition~\ref{def:gl0} computing the unnormalized $\glf_0$ homology. Filter the complex by $\deg_\sfT$. The differential $\partial^*$ raises this degree by $1$, while $d_0^*$ preserves it. That is, $d_0^*$ is the differential of the associated graded complex. 
  Consequently, there exists a spectral sequence converging to the unnormalized $\glf_0$ homology. and compatible with the gradings $\sfq$ and $\sft$, whose first page is the homology of the complex
  \begin{equation}\label{eq:associated_graded}
    \left(H_*(\cF'(\beta)\otimes\Lambda^*V',d'_+),d_0^*\right).
  \end{equation}

  By \cite[Proposition~5.8]{RobertWagnerAlexander}, this can be understood as a cube of resolutions formulation for $\glf_0$-homology.
  Let $\beta = \sigma_{i_1}^{\epsilon_1} \cdots \sigma_{i_r}^{\epsilon_r}$, where $r$ is the length of the braid word $\beta$.
  For $\cc=(c_1,\dots,c_{r})\in\{0,1\}^{r}$, we construct the associated Bott--Samelson bimodule $F_{\cc}$ as follows.
  Define $F_{\cc}$ as the product of $F_{k,c_k}$, where 
    \[F_{k,c_k}=\begin{cases}
	B'_{i_k}(-1) & \epsilon_k=1,\ c_k=0\\
	R' & \epsilon_k=1,\ c_k=1\\
      R' & \epsilon_k=-1,\ c_k=0,\\
    B'_{i_k}(1) & \epsilon_k=-1,\ c_k=1.
\end{cases}\]

In other words, we take the reduced Rouquier complex $F'_{i_k}$ or $\ol{F}'_{i_k}$ depending on whether $\epsilon_k=1$ or $\epsilon_k=-1$. Depending on $c_k$, we take either its first or the second non-zero term. In particular, each of the $F_{\cc}$ is a reduced Bott--Samelson bimodule $\BS'(\ubar{w}_{\cc})$, up to a grading shift. Here, the word
$\ubar{w}_{\cc}$ is formed by the letters $\tau_{i_k}$, where we take only those indices $k$ for which $\epsilon_k=1$ and $c_k=0$, or $\epsilon_k=-1$ and $c_k=1$.

The underlying module of the complex $\cF'(\beta)$ is clearly the sum of $F_{\cc}$, and the complex in \eqref{eq:associated_graded} is the direct sum over $\cc$ of the complexes $(H_*(F_{\cc}\otimes\Lambda^*V',d'_+),d_0^*)$. By Lemma~\ref{lem:disconnected} the homology of the summand at $\cc$ is zero unless each $\tau_j$ lies within $\ubar{w}_{\cc}$. The term $F_{\cc}\otimes\Lambda^*V'$ is supported in $\sfT$-degree $n_-(\cc)-n_+(\cc)$, where $n_+(\cc)$ denotes the number of indices $k$ satisfying $\epsilon_k=1$ and $c_k=0$, and $n_-(\cc)$ denotes the number of indices $k$ satisfying $\epsilon_k=-1$ and $c_k=1$.

Consider an element $\cc$ for which the corresponding summand on the first page is nontrivial. Then $\ubar{w}_{\cc}$ must contain every $\tau_j$. If $\sigma_j^{-1}$ does not occur in $\beta$, the occurrence of $\tau_j$ in $\ubar{w}_{\cc}$ must arise from a positive letter $\sigma_{i_k}=\sigma_j$ with $c_k=0$. Each such choice contributes to $n_+(\cc)$. Consequently, $n_+(\cc)$ is at least the number of indices $j$ for which $\sigma_j^{-1}$ does not occur in $\beta$, that is, $n_+(\cc)\ge u_-(\beta)$. Since, by definition, $n_-(\cc)\le n_-(\beta)$, we obtain
\[
\deg_\sfT=n_-(\cc)-n_+(\cc)\le n_-(\beta)-u_-(\beta).
\]

As $\deg_\sfA\ge 0$, \eqref{eq:sfaqt} gives $\sft=\deg_\sfT-\deg_\sfA\le n_-(\beta)-u_-(\beta)$ on the first page, hence also on the unnormalized $\glf_0$ homology, which is its subquotient. The normalization $\Sigma_0$ raises the $\sft$-grading by $a(\beta)=n_+(\beta)-n_-(\beta)$. Hence $H^{\glf_0}(L_\beta)$ is supported in $\sft\le n_+(\beta)-u_-(\beta)$. The spectral sequence of Theorem~\ref{thm:gilmore} preserves the $\sft$-grading, and $\wh{\sfM}=-\sft$ by \eqref{eq:AlexanderMaslov} and \eqref{eq:sfaqt}.
\end{proof}

The following corollaries specialize Theorem~\ref{thm:hf_1} to positive and almost positive braids, proving Theorem~\ref{thm:hf_intro2}.

\begin{corollary}\label{cor:hf_positive}
  Suppose $\beta\in B_m$ is a positive braid whose closure is a knot. Then $\WHF(L_\beta)$ is supported in Maslov gradings $\wh{\sfM}\ge -2g_3(L_\beta)$.
\end{corollary}
\begin{proof}
  Since $\beta$ is positive, no $\sigma_j^{-1}$ occurs in $\beta$. Hence $u_-(\beta)=m-1$ and $n_+(\beta)=a(\beta)=2g_3(L_\beta)+m-1$; see Section~\ref{sec:braidpositivelinks}.
\end{proof}
\begin{corollary}\label{cor:hf_almost}
  Suppose $\beta\in B_m$ is an almost positive braid whose closure is a knot. Then $\WHF(L_\beta)$ is supported in Maslov gradings $\wh{\sfM}\ge -2g_3(L_\beta)-2$.
\end{corollary}
\begin{proof}
  Here $u_-(\beta)=m-2$ and $n_+(\beta)=a(\beta)+1$. Moreover, $a(\beta)=2g_3(L_\beta)+m-1$ by the proof of Theorem~\ref{thm:almost}.
\end{proof}

The bound from Corollary~\ref{cor:hf_positive} can be further refined using the techniques of the proof of Theorem~\ref{thm:hf_1}.
\begin{theorem}\label{thm:hf_2}
  Suppose $\beta\in B_m$ is a positive braid whose closure $L_\beta$ is a knot. Set $g=g_3(L_\beta)$. Then, $\WHF(L_\beta)$ is supported in the region
  \[
    \wh{\sfM}\ \ge\ \max\left(-2g,\ 2\wh{\sfA}-2g\right).
  \]
  Furthermore, equality $\wh{\sfM}=-2g$ may occur only in Alexander grading $\wh{\sfA}=-g$ and equality $\wh{\sfM}=2\wh{\sfA}-2g$ may occur only in Alexander grading $\wh{\sfA}=g$.
\end{theorem}
\begin{proof}
  The bound $\wh{\sfM}\ge -2g$ follows from Corollary~\ref{cor:hf_positive}. Throughout this proof, we will use the notations established in the proof of Theorem~\ref{thm:hf_1}, and write $K=L_\beta$.
  
  Since $\beta$ is positive, for each $\cc\in\{0,1\}^r$, the length $|\ubar{w}_{\cc}|$ is precisely the number of indices $k$ for which $c_k=0$. Hence, the term  $F_{\cc}\otimes\Lambda^*V'$ lies in $\deg_\sfT=-|\ubar{w}_{\cc}|$.

  For a positive braid $\beta$, each $F_{\cc}$ is a tensor product of factors of the form $B_i(-1)$ and $R$. In particular, $F_{\cc}$ is supported in non-negative $\sfQ$-degrees and has vanishing $\sfA$-degree, since the $\sfA$-grading arises entirely from the exterior algebra factor $\Lambda^*V'$. Recall from \eqref{eq:sfaqt} that the gradings $\sfq$ and $\sft$ are given by $\sfq=\deg_\sfQ-2\deg_\sfA$ and $\sft=\deg_\sfT-\deg_\sfA$, respectively. Consequently, $F_{\cc}$ is supported in non-negative $\sfq$-degrees.
  The generators $v'_j$ of $\Lambda^*V'$ have degrees $\sfA\sfQ^2$, that is, their $\sfq$-degree is zero. In particular,
  $\sfq\ge 0$ on the whole complex.

  Given this, we return to studying the first page of the spectral sequence of Theorem~\ref{thm:hf_1}. If the summand corresponding to a resolution $\cc$ is non-trivial, then $\ubar{w}_{\cc}$ must contain every $\tau_j$, in particular $|\ubar{w}_{\cc}|\ge m-1$. 

	Suppose $|\ubar{w}_{\cc}|=m-1$. Then, each of the $\tau_j$ occurs precisely once, so $F_{\cc}$ is the product of $B'_1(-1),B'_2(-1),\dots,B'_{m-1}(-1)$ in some order. We have $B_i\otimes B_j\cong B_j\otimes B_i$ if $|i-j|\ge 2$. Moreover, Hochschild homology does not change under a cyclic permutation of the factors. Any permutation of $1,\dots,m-1$ can be brought to the identity by the two operations: permuting elements at distance at least two and cyclic permutation. Thus the homology of $F_{\cc}\otimes \Lambda^*V'$ is the same as the homology of $B'_1(-1)\otimes\dots\otimes B'_{m-1}(-1)\otimes\Lambda^*V'$. The latter situation is considered in \cite{BPRW}, where it is called \emph{a chain of dumbbells}. In \cite[proof of Proposition 3.13]{BPRW}, see also \cite[Remark 3.14]{BPRW}, it is proved that in this case
  \[H_*(H_*(F_{\cc}\otimes\Lambda^*V',d'_+),d_0^*)=\Q\]
  is generated by $1\otimes\dots\otimes 1$, having $\sfq=0$. This implies that the $E_1$-page of the spectral sequence of Theorem~\ref{thm:hf_1} has the following properties.
  \begin{itemize}
    \item The classes with $|\ubar{w}_{\cc}|=m-1$ have $\sfq=0$;
    \item The classes with $\sfq\ge 2$ can be non-trivial only if
      $|\ubar{w}_{\cc}|\ge m$. Such classes have $\deg_\sfT\le -m$ and $\deg_\sfA\ge 0$, hence $\sft\le -m$.
  \end{itemize}
  
  The normalization $\Sigma_0$ shifts $\sfq$ by $m-1-a(\beta)=-2g$. Also $\sfq=2\wh{\sfA}$ by \eqref{eq:AlexanderMaslov}. Thus, the Alexander grading $\wh{\sfA}=-g$ corresponds to $\sfq=0$ in the unnormalized complex. Also $\wh{\sfA}>-g$ if $\sfq\ge 2$. Moreover, $\Sigma_0$ raises $\sft$ by $a(\beta)=2g+m-1$.

  That is, the part of $H^{\glf_0}(K)$ in Alexander gradings $\wh{\sfA}>-g$ is supported in $\sft\le 2g-1$. By Theorem~\ref{thm:gilmore}, the same holds for $\WHF(K)$, and $\wh{\sfM}=-\sft$. Hence $\wh{\sfM}\ge 1-2g$ whenever $\wh{\sfA}>-g$, that is, $\wh{\sfM}=-2g$ occurs only for $\wh{\sfA}=-g$.

  The rest of the proof follows directly from the symmetry of $\WHF$. If $(\wh{\sfA},\wh{\sfM})$ lies in the support, then so does $(-\wh{\sfA},\wh{\sfM}-2\wh{\sfA})$. Applying the above to this point gives $\wh{\sfM}-2\wh{\sfA}\ge -2g$, with equality only if $\wh{\sfA}=g$.
\end{proof}
\begin{remark}
  If $\beta$ satisfies the assumptions of Theorem~\ref{thm:hf_2}, then $L_\beta$ is fibered (as the closure of a positive braid, by Stallings' theorem \cite{Stallings}). Next,	by a theorem of Ozsv\'ath and Szab\'o, $\WHF(L_\beta)$ in degree $\wh{\sfA}=g$ is one-dimensional, see \cite{OScontact}. Its Maslov grading is determined by the $\tau$-invariant, which is equal to $g$ for positive braid knots, so the class of $\wh{\sfA}=g$ has $\wh{\sfM}=0$. By the symmetry of $\WHF$, the group in degree $\wh{\sfA}=-g$ is one-dimensional and has $\wh{\sfM}=-2g$.

  However, the fact that classes with $\wh{\sfA}>-g$ do not have $\wh{\sfM}=-2g$, and that classes with $\wh{\sfA}<g$ do not have $\wh{\sfM}=2\wh{\sfA}-2g$, does not follow directly from the result of Ozsv\'ath and Szab\'o.
\end{remark}

\section{Examples}\label{sec:examples}
\subsection{Strongly quasipositive knots of span 3}\label{sub:span3}
Theorem~\ref{thm:strongly} was stated for strongly quasipositive braids of span at most $2$. We will show
that the statement fails for the span~$3$ case. Define
\[
\beta\defeq\sigma_{1,2}\,\sigma_{2,3}\,\sigma_{3,4}\,\sigma_{1,3}\,\sigma_{2,4}\in B_5.
\]
The algebraic length of $\beta$, $a(\beta)$, is the number of strongly quasipositive bands for $\beta$, that is, $a(\beta)=5$. Also
the number of generators of $\beta$ is $19$. The canonical Seifert surface for the closure $L_\beta$ consists of 5 disks connected
with $5$ bands, so an annulus. Hence, $L_\beta$ is a two-component link with $g_3(L_\beta)=0$. The rational Khovanov homology
of $L_\beta$ is
\begin{multline*}
t^{-2}q^{-2}+t^{-2}+1+2q^{2}+tq^{2}+tq^{6}+t^{2}q^{4}+2t^{2}q^{6}\\
{}+t^{3}q^{8}+t^{3}q^{10}+t^{4}q^{8}+t^{5}q^{12}+t^{6}q^{10}+t^{7}q^{14}+t^{9}q^{16}+t^{10}q^{20}.
\end{multline*}
Set $b=g_3(L_\beta)+\ell-1=1=\frac12(a(\beta)+\ell-m)$. Theorem~\ref{thm:strongly} predicts that $\HHH(L_\beta)$ is supported at $\sfT$-degrees
at most $b$. If that held, the arguments of the proof Theorem~\ref{thm:glN_main} would imply that $\Kh(L_\beta)$ is not supported in non-negative
homological degrees. However, the term $t^{-2}q^{-2}$ in the Poincar\'e polynomial shows this is not the case.
\begin{corollary}
  Theorem~\ref{thm:strongly} fails for general strongly quasipositive links of span $3$.
\end{corollary}
The statement of Theorem~\ref{thm:strongly} does not hold for strongly quasipositive \emph{knots} of span $3$. To see this, consider $\beta'\defeq\sigma_{1,2}\beta$. This is a genus $1$ strongly quasipositive knot. The part of $\Kh(L_{\beta'})$ in negative homological degrees has Poincar\'e polynomial $t^{-2}q^{-1}+t^{-1}q^{3}$. The same arguments apply.

\subsection{The Tru\"ol knot}
Corollary~\ref{cor:hf_positive} states that $\WHF$ of a braid positive knot is supported in Maslov gradings $\wh{\sfM}\ge -2g_3$. We show that this does not hold for general strongly quasipositive knots. Consider the satellite of the mirror of $10_{140}$ studied in \cite{truoel_sqp}, which is the $K_1$ knot of \cite{borodziktruoel}. 
Its hat Floer homology is computed in \cite{borodziktruoel} using SnapPy; the dimensions of $\WHF_{\wh{\sfM}}(K_1,\wh{\sfA})$ are as follows.
\[
\begin{array}{c|cccccc}
 & \wh{\sfM}=-3 & -2 & -1 & 0 & 1 & 2\\ \hline
\wh{\sfA}=1 & & & 2 & 3 & 2 & 2\\
\wh{\sfA}=0 & & 4 & 5 & 4 & 4 & \\
\wh{\sfA}=-1 & 2 & 3 & 2 & 2 & &
\end{array}
\]
Thus $\WHF(K_1)$ has non-trivial elements in Maslov grading $-3<-2g_3(K_1)$. 

\appendix
\section{Comparison of gradings}\label{sec:appendix_gradings}

In the construction of the spectral sequence from the triply graded homology to the $\slf_N$ homology, we used a translation between two grading conventions: the one used in this paper, coming from Hochschild homology, and the one used by Rasmussen in \cite{Rasmussen}. The two approaches lead to the same invariant by \cite{Khovanov_SoergeBimodules_KRhomology}. However, to the best of our knowledge, a direct translation between the grading conventions has not appeared in the literature. The following result fills the gap.

\begin{theorem}\label{thm:Gradingconvention}
Let \(\beta\in B_m\) be a braid whose closure \(\widehat{\beta}\) is a connected diagram representing an \(\ell\)-component link. Write $\HHH^{q,a,t}(\beta)$ for the part of $\HHH(\beta)$ in degree $(\deg_\sfQ,\deg_\sfA,\deg_\sfT)=(q,a,t)$. Then
\[
\wt{H}^{\sfi,\sfj,\sfk}(\wh{\beta})\cong\HHH^{q,a,t}(\beta),\text{ where }
\sfi=q-2a+\ell,\quad \sfj=-2a-\ell,\quad \sfk=2t-\ell.
\]
Conversely, the image of $\wt{H}^{\sfi,\sfj,\sfk}(\wh{\beta})$ has
\[
\deg_\sfQ=\sfi-\sfj-2\ell,\quad \deg_\sfA=-\tfrac12(\sfj+\ell),\quad \deg_\sfT=\tfrac12(\sfk+\ell).
\]
\end{theorem}

As Theorem~\ref{thm:Gradingconvention} is essentially due to Khovanov, we do not
provide a complete proof. Instead, we provide enough parts of it, so
that the grading shifts are visible. This takes the remaining part of the appendix.

\subsection{Variables}\label{sub:variables}
We set up some conventions. We read the braid word $\beta$ from the bottom to the top. Write
\[\beta=\sigma_{i_1}^{\epsilon_1}\sigma_{i_2}^{\epsilon_2}\dots\sigma_{i_r}^{\epsilon_r},\]
and let $D$ be the diagram obtained by closing $\beta$. Each letter $\sigma_i$, respectively $\sigma_i^{-1}$, of $\beta$ gives a positive, respectively negative, crossing of $D$. We assume $r\ge 1$; if $r=0$, then $m=1$, and the theorem is verified directly.

Before we pass to the proof, we discuss variables appearing in both constructions.
The Hochschild complex of Section~\ref{sec:HOMFLY-PT_homology} uses only the variables $x_k,y_k$ at the bottom and at the top of the braid, whereas the complex of \cite{Rasmussen} has a variable for each edge of $D$ (i.e. an arc connecting two crossings).  To compare the two sets of variables, we use variables at all the levels of the braid. The construction appears in \cite[Figure 4]{Khovanov_SoergeBimodules_KRhomology}.

Cut $\beta$ by horizontal lines between consecutive crossings. For $s=0,\dots,r$, we let $x^{(s)}_1,\dots,x^{(s)}_m$ be the variables assigned to the strands at the level between the $s$-th and the $(s+1)$-th crossing. Let $R^{(s)}=\Q[x^{(s)}_1,\dots,x^{(s)}_m]$. The ring $R^{(s)}$ is considered as a graded ring with all variables having degree $2$. We also use the special notation $x_k=x^{(0)}_k$ and $y_k=x^{(r)}_k$, that is, the bottom and top variables. We set $R^e=R^{(0)}\otimes R^{(r)}=\Q[x_1,\dots,x_m,y_1,\dots,y_m]$.
Consider the $s$-th crossing. With $i=i_s$, we associate with it the following linear forms

\begin{equation}\label{eq:linear_forms}
	x^{(s-1)}_j-x^{(s)}_j\ \ (j\neq i,i+1),\quad \rho^{(s)}=x^{(s)}_{i}+x^{(s)}_{i+1}-x^{(s-1)}_{i}-x^{(s-1)}_{i+1}.
\end{equation}

The following simplification of the notation will be used. When we discuss a single crossing, on the strands $i$ and $i+1$, we drop the level from the notation. That is, we write $x_k$ for the variables below the crossing and $y_k$ for the variables above it, so that
\[
\rho_i=y_i+y_{i+1}-x_i-x_{i+1},\quad 
g^0_i=y_i-x_i,\quad 
g^1_i=-(y_i-x_i)(y_i-x_{i+1}),
\]
and the remaining forms of~\eqref{eq:linear_forms} are $x_j-y_j$. These are elements of $R^e$, where $R$ acts from the left via the $x_k$ and from the right via the $y_k$.

\subsection{Triply graded HOMFLY-PT via Rasmussen's approach}\label{sub:rasmussen_complex}
We recall some details of the construction of the triply graded homology of \cite{KR2} using the approach of Rasmussen \cite{Rasmussen}. 
An edge of $D$ is an arc of a strand between two consecutive crossings on that strand; it may pass through several levels. The \emph{edge ring} $\cR=R(D)$ is the polynomial ring in variables assigned to the edges, modulo the relations $\rho=0$ for all the crossings. 

The ring $\cR$ has a grading, obtained by declaring that all the variables have degree $2$. When we consider triply graded $\cR$ modules, we will use the following convention.
\begin{convention}\label{conv:Rasmussen_Shift}
For a triply graded module $S$, we write $S\{x,y,z\ebr$ for the module with the gradings shifted in such a way that the $u\in S$ in degree $(0,0,0)$ has degree $(x,y,z)$ in $S\{x,y,z\ebr$.
This convention is opposite to Convention~\ref{conv:Shift}. We use $\{\cdot\ebr$
shifts only using the present convention: it is the one adopted by Rasmussen
in \cite{Rasmussen}, as the subscript $\sfR$ suggests.
\end{convention}

To each crossing we associate a bicomplex as in \cite[Section 2.5]{Rasmussen}. For a positive crossing between the $i$-th and $(i+1)$-st strands, we set
\begin{equation} \label{eqn:Positivecrossing_MF}
C_i^+\defeq
\begin{tikzcd}
\cR\{0,-2,0\ebr 
  \arrow[r, "g^0_i"] 
& \cR\{0,0,0\ebr \\
\cR\{2,-2,-2\ebr
  \arrow[u, "x_{i+1}-y_i"] 
  \arrow[r, "g^1_i"] 
& \cR\{0,0,-2\ebr
  \arrow[u, "1"' right] 
\end{tikzcd}
\end{equation}
For a negative crossing, we define
\begin{equation} \label{eqn:Negativecrossing_MF}
C_i^-\defeq
\begin{tikzcd}
\cR\{0,-2,2\ebr
  \arrow[r, "g^1_i"] 
& \cR\{-2,0,2\ebr \\
\cR\{0,-2,0\ebr 
  \arrow[u, "1"] 
  \arrow[r, "g^0_i"] 
& \cR\{0,0,0\ebr
  \arrow[u, "x_{i+1}-y_i"']
\end{tikzcd}
\end{equation}
The internal grading inherited from $\cR$, together with the horizontal and vertical gradings of the bicomplex, defines a triple grading. We denote the tridegree of a homogeneous element by $(\sfi,\sfj,\sfk)$, with the entries corresponding to the internal, horizontal, and vertical degrees, respectively.

The horizontal arrows are the maps $d_+$, of degree $(2,2,0)$, which will eventually correspond to the Hochschild differential. The vertical arrows are the maps $d_v$, of degree $(0,0,2)$, which will correspond to the Rouquier differential. We also write $\chi_1$ for the vertical map of $C_i^+$ and $\chi_0$ for the vertical map of $C_i^-$.

The complex $C(D)$ is the tensor product over $\cR$ of the complexes of all crossings. The unreduced complex is $\wt{C}(D)=C(D)\otimes U$, where $U=\Lambda[\theta]$ with $\theta$ in degree $(0,-2,0)$ and $d_+\theta=d_v\theta=0$; see \cite[Section~2.8]{Rasmussen}. Finally, by \cite[Definition~2.14]{Rasmussen},
\begin{equation}\label{eq:rasmussen_normalization}
\wt{H}(D)=H\left(H(\wt{C}(D),d_+),d_v^*\right)\{-a(\beta)+m,\,a(\beta)+m,\,a(\beta)-m\ebr.
\end{equation}

\subsection{Proof of Theorem~\ref{thm:Gradingconvention}}\label{sub:proof_gradingconvention}

Consider the unreduced complex $\wt{C}(D)$. Its gradings are $\sfi$, $\sfj$ and $\sfk$. Introduce new gradings by
\begin{equation}\label{eq:regrading}
\deg_\sfQ\defeq\sfi-\sfj,\quad 
\deg_\sfA\defeq-\tfrac12\sfj,\quad 
\deg_\sfT\defeq\tfrac12\sfk.
\end{equation}
Under this grading convention, $S\{x,y,z\ebr=\sfQ^{x-y}\sfA^{-y/2}\sfT^{z/2}S$, the variables have degree $\sfQ^2$, while the differentials $d_+$ and $d_v$ have degrees $\sfA^{-1}$ and $\sfT$, respectively, in agreement with the degrees of the Hochschild and Rouquier differentials. The generator $\theta$ has degree $\sfA\sfQ^2$, and the normalization in \eqref{eq:rasmussen_normalization} is given by
\begin{equation}\label{eq:rasmussen_shift}
\sfQ^{-2a(\beta)}\sfA^{-\frac12(a(\beta)+m)}\sfT^{\frac12(a(\beta)-m)}.
\end{equation}

We begin by identifying the modules. Consider a single crossing on the strands $i$ and $i+1$, with the notation of Subsection~\ref{sub:variables}.
\begin{lemma}\label{lem:koszul_Bi}
  Let $I\subset R^e$ be the ideal generated by $x_j-y_j$ for $j\neq i,i+1$.
  Then $R^e/(I,\rho_i,g^1_i)\cong B_i(-1)$ and $R^e/(I,\rho_i,g^0_i)\cong R$ as graded $R$-bimodules.
\end{lemma}
\begin{proof}
  Use the relations $x_j-y_j=0$ to eliminate $y_j$ for $j\neq i,i+1$. Next, use $\rho_i$ to set $y_{i+1}=x_i+x_{i+1}-y_i$. That is, $R^e/(I,\rho_i)\cong R[y_i]$.

  Next, $R^e/(I,\rho_i,g^0_i)=R[y_i]/(g^0_i)=R$.
  Finally, $g^1_i\equiv y_iy_{i+1}-x_ix_{i+1}$ modulo $\rho_i$, so the map $x_k\mapsto x_k\otimes 1$, $y_k\mapsto 1\otimes x_k$ induces a well defined surjection $R[y_i]/(g^1_i)\to R\otimes_{R^{\tau_i}}R=B_i(-1)$. It takes the basis $1,y_i$ of the source over $R$ to the basis $1\otimes 1,1\otimes x_i$ of the target, hence it is an isomorphism.
\end{proof}
To relate the complexes \eqref{eqn:Positivecrossing_MF} and~\eqref{eqn:Negativecrossing_MF} to the Rouquier complexes, we introduce more notation. Namely, if $S$ is a graded ring and $f_1,\dots,f_k$ are homogeneous elements of $S$, we consider the Koszul complex
\[
\cK_S(f_1,\dots,f_k)=\left(S\otimes\Lambda^*\langle u_1,\dots,u_k\rangle,\ d_+=\sum_l f_l\,\delta_{u_l}\right),\quad \deg u_l=\sfA\sfQ^{\deg_\sfQ f_l}.
\]
Here, $u_l$ are formal variables, and $\delta_{u_l}$ is the contraction
with $u_l$. With the gradings~\eqref{eq:regrading}, the rows of \eqref{eqn:Positivecrossing_MF} and~\eqref{eqn:Negativecrossing_MF} are Koszul complexes over $\cR$ of a single element, namely
\begin{equation}\label{eq:crossing_koszul}
  C_i^+=\left(\sfT^{-1}\cK_\cR(g^1_i)\xrightarrow{\chi_1}\cK_\cR(g^0_i)\right),\quad
C_i^-=\left(\cK_\cR(g^0_i)\xrightarrow{\chi_0}\sfQ^{-2}\sfT\,\cK_\cR(g^1_i)\right).
\end{equation}
In $C_i^\pm$, the linear forms~\eqref{eq:linear_forms} are relations of the ring $\cR$. 
Set
\[
	\cK_i^0=\cK_{R^e}\left((x_j-y_j)_{j\neq i,i+1},\rho_i,g^0_i\right),\quad
\cK_i^1=\cK_{R^e}\left((x_j-y_j)_{j\neq i,i+1},\rho_i,g^1_i\right).
\]
By Lemma~\ref{lem:koszul_Bi}, $\cK_i^0$ is a free resolution of $R$, while
$\cK_i^1$ is a free resolution of $B_i(-1)$. Let
\begin{equation}\label{eq:crossing_open}
  \cP_i^+=\left(\sfT^{-1}\cK_i^1\xrightarrow{\chi_1}\cK_i^0\right),\qquad
\cP_i^-=\left(\cK_i^0\xrightarrow{\chi_0}\sfQ^{-2}\sfT\,\cK_i^1\right),
\end{equation}
where $\chi_1$ and $\chi_0$ act as in~\eqref{eqn:Positivecrossing_MF} and~\eqref{eqn:Negativecrossing_MF} on the exterior generator corresponding to $g^1_i$ or $g^0_i$, and as the identity on the remaining exterior generators.

Now we extend the isomorphism of Lemma~\ref{lem:koszul_Bi} further.
\begin{lemma}\label{lem:chi_mu_lambda}
  Under the isomorphisms of Lemma~\ref{lem:koszul_Bi}, the map induced on the homology of $d_+$ by
  $\chi_1$ in $\cP_i^+$ is $\mu\colon B_i(-1)\to R$, and the map induced by $\chi_0$ in $\cP_i^-$ is 
  $-\frac12\lambda\colon R\to B_i(1)$.
\end{lemma}
\begin{proof}
  By Lemma~\ref{lem:koszul_Bi}, the homology of $d_+$ is concentrated in
  Koszul degree $0$, where it is $R[y_i]/(g^1_i)\cong B_i(-1)$, respectively
  $R[y_i]/(g^0_i)\cong R$. On this degree, $\chi_1$ is the identity, so it
  induces the quotient map $R[y_i]/(g^1_i)\to R[y_i]/(g^0_i)$, which is
  well-defined because $g^0_i$ divides $g^1_i$. 
  Under the identification of $R[y_i]/(g^1_i)$ with $B_i(-1)=R\otimes_{R^{\tau_i}}R$,  
  this is a map of bimodules taking $1\otimes 1$ to $1$. So this map is $\mu$.

  On Koszul degree $0$, the map $\chi_0$ is the multiplication by $x_{i+1}-y_i$. It induces a map
  $R[y_i]/(g^0_i)\to R[y_i]/(g^1_i)$, well-defined because
  $(x_{i+1}-y_i)g^0_i=g^1_i$. The map takes $1$ to $x_{i+1}-y_i$. On the other hand,
  $\lambda(1)=(x_i-x_{i+1})\otimes 1+1\otimes(x_i-x_{i+1})$ corresponds to
  $x_i-x_{i+1}+y_i-y_{i+1}$, which is equal to $-2(x_{i+1}-y_i)$ modulo
  $\rho_i$. 
  That is, the induced map is $-\frac12\lambda$. The grading shift $\sfQ^{-2}$ in~\eqref{eq:crossing_open} turns the target $B_i(-1)$ into $B_i(1)$.
  \end{proof}
  \begin{corollary}\label{cor:free}
    The homology of $\cP_i^+$ and $\cP_i^-$ with respect to $d_+$ is concentrated in $\deg_\sfA=0$. Moreover,
    $\left(H(\cP_i^+,d_+),d_v^*\right)\cong F_i$ and $\left(H(\cP_i^-,d_+),d_v^*\right)\cong\ol{F}_i$. That is, $\cP_i^+$ and $\cP_i^-$ are free resolutions of the Rouquier complexes $F_i$ and $\ol{F}_i$.
  \end{corollary}

  We pass to the whole braid. For the $s$-th crossing, we regard $\cP_{i_s}^{\epsilon_s}$ as a complex over $R^{(s-1)}\otimes R^{(s)}$, with $x^{(s-1)}_k$ in the role of $x_k$ and $x^{(s)}_k$ in the role of $y_k$. Write
  \[\cP(\beta)=\cP_{i_1}^{\epsilon_1}\otimes_{R^{(1)}}\cP_{i_2}^{\epsilon_2}\otimes_{R^{(2)}}\dots\otimes_{R^{(r-1)}} \cP_{i_r}^{\epsilon_r}.\]
  The construction of $\cP(\beta)$ resembles the construction of $\cF(\beta)$ in Subsection~\ref{sub:rouquier}. The complex $\cP(\beta)$ is a complex of free modules over the polynomial ring in all the variables $x^{(s)}_k$, $0\le s\le r$. In particular, it is a complex of free $R^e$-modules. The terms of $\cP_i^\pm$, and the bimodules $R$ and $B_i$, are free as left and as right $R$-modules. Therefore, Corollary~\ref{cor:free} implies the following statement.
  \begin{corollary}\label{cor:freeP2}
    The homology $H(\cP(\beta),d_+)$ is concentrated in $\deg_\sfA=0$, and there is an isomorphism $\left(H(\cP(\beta),d_+),d_v^*\right)\cong\cF(\beta)$ of complexes of graded $R$-bimodules.
  \end{corollary}

  Now we close the braid, which identifies $y_k=x^{(r)}_k$ with $x_k=x^{(0)}_k$. That is,
  we consider the complex $\cP(\beta)\otimes_{R^e}R$. The following
	corollary has rather straightforward proof, which we omit.
\begin{corollary}\label{cor:closing}
  There is an isomorphism of complexes
  \[
    \left(H(\cP(\beta)\otimes_{R^e}R,d_+),\,d_v^*\right)\cong
    \left(\HH_*(\cF(\beta)),\,\partial^*\right),
  \]
  where Hochschild homology is taken term by term.
\end{corollary}
\begin{proof}
  By Corollary~\ref{cor:freeP2}, the complex $(\cP(\beta),d_+)$ is a
  resolution of $\cF(\beta)$ by free $R^e$-modules, in each degree $\deg_\sfT$ separately. Hence
  $H(\cP(\beta)\otimes_{R^e}R,d_+)=\Tor^{R^e}_*(\cF(\beta),R)
  =\HH_*(\cF(\beta))$. The differential $d_v$ is a chain map of resolutions that covers the differential $\partial$ of $\cF(\beta)$.
  Therefore the map it induces on $\Tor$ is $\partial^*$.
\end{proof}

Corollary~\ref{cor:closing} can be used to find an explicit isomorphism
between the triply graded homology via Rasmussen's construction and via
the Soergel bimodules. We omit the details, similar to those in \cite{Khovanov_SoergeBimodules_KRhomology}.

The last step is to trace the gradings. We first consider the grading in the unnormalized complex.
\begin{itemize}
  \item \emph{The $\sfA$-grading.} In each of the complexes $\cP(\beta)\otimes_{R^e}R$, $\cP(\beta)\otimes_{R^e}\cK_R$ and $\CH(\beta)$, the $\sfA$-grading is
    the number of exterior generators; for $\CH(\beta)$ this is the Hochschild grading of $\Lambda^*V$. The same holds for $\wt{C}(D)$ with the grading $\deg_\sfA=-\frac12\sfj$ of~\eqref{eq:regrading}. In \eqref{eqn:Positivecrossing_MF} and~\eqref{eqn:Negativecrossing_MF}, the left column, which is spanned by the exterior generator in~\eqref{eq:crossing_koszul}, has $\sfj=-2$, the right column has $\sfj=0$, and $\theta$ has $\sfj=-2$. 

  \item \emph{The $\sfT$-grading.} In the complexes $C_i^+$, $C_i^-$, $\cP_i^+$ and $\cP_i^-$, the $\sfT$-grading increases by $1$ along the vertical arrows, and the shifts are those of $F_i$ and $\ol{F}_i$; see Corollary~\ref{cor:free}.
  \item \emph{The $\sfQ$-grading.} In all the complexes, the variables have degree $\sfQ^2$, and the exterior generator corresponding to an element $f$ has degree $\sfA\sfQ^{\deg_\sfQ f}$. In particular, $\theta$ and the generators of $V$ have degree $\sfA\sfQ^2$. The remaining identifications are those of Lemma~\ref{lem:koszul_Bi}, which take $1$ to $1\otimes 1$.
\end{itemize}

To fix the normalized gradings, note that  
by Theorem~\ref{thm:HOMFLYdefn}, the grading shift
\[\sfQ^{-2(a(\beta)+\ell)}\sfA^{-\frac12(a(\beta)+\ell+m)}\sfT^{\frac12(a(\beta)+\ell-m)}\]
is used to obtain $\HHH(\beta)$, whereas the grading shift used to define Rasmussen's unreduced homology is given by~\eqref{eq:rasmussen_shift} to obtain $\wt{H}(\wh{\beta})$. The two shifts differ by $(\sfQ^{-2}\sfA^{-1/2}\sfT^{1/2})^{\ell}$. Hence
\[
\HHH(\beta)\cong\sfQ^{-2\ell}\sfA^{-\ell/2}\sfT^{\ell/2}\,\wt{H}(\wh{\beta}),
\]
where $\wt{H}(\wh{\beta})$ carries the gradings~\eqref{eq:regrading}. A class of $\wt{H}^{\sfi,\sfj,\sfk}(\wh{\beta})$ has $(\deg_\sfQ,\deg_\sfA,\deg_\sfT)=(\sfi-\sfj,\,-\frac12\sfj,\,\frac12\sfk)$. After the shift, it lies in
\[
(q,a,t)=\left(\sfi-\sfj-2\ell,\ -\tfrac12(\sfj+\ell),\ \tfrac12(\sfk+\ell)\right).
\]
Solving for $\sfi,\sfj,\sfk$ gives $\sfi=q-2a+\ell$, $\sfj=-2a-\ell$ and $\sfk=2t-\ell$. 
This concludes the proof of Theorem~\ref{thm:Gradingconvention}.

\bibliographystyle{amsalpha}
\def\MR#1{}
\bibliography{main}

@article {RobertWagnerSymmetric,
    AUTHOR = {Robert, Louis-Hadrien and Wagner, Emmanuel},
     TITLE = {Symmetric {K}hovanov-{R}ozansky link homologies},
   JOURNAL = {J. \'Ec. polytech. Math.},
  FJOURNAL = {Journal de l'\'Ecole polytechnique. Math\'ematiques},
    VOLUME = {7},
      YEAR = {2020},
     PAGES = {573--651},
      ISSN = {2429-7100,2270-518X},
   MRCLASS = {57K18 (17B10 17B37)},
  MRNUMBER = {4086581},
       DOI = {10.5802/jep.124},
       URL = {https://doi.org/10.5802/jep.124},
}

@article {Stosic_PositiveBraids,
	AUTHOR = {Sto\v{s}i\'{c}, Marko},
	TITLE = {On conjectures about positive braid knots and almost
	alternating torus knots},
	JOURNAL = {J. Knot Theory Ramifications},
	FJOURNAL = {Journal of Knot Theory and its Ramifications},
	VOLUME = {19},
	YEAR = {2010},
	PAGES = {1471--1486},
	ISSN = {0218-2165},
	MRCLASS = {57M25 (57M27)},
	MRNUMBER = {2746199},
	MRREVIEWER = {Se-Goo Kim},
	DOI = {10.1142/S0218216510008509},
	URL = {https://doi.org/10.1142/S0218216510008509},
}

@article{BPRW,
 	title={A proof of {D}unfield-{G}ukov-{R}asmussen Conjecture}, 
 	author={Anna Beliakova and Krzysztof K. Putyra and Louis-Hadrien Robert and Emmanuel Wagner},
 	year={2025},
 	eprint={2210.00878},
 	note={preprint, arXiv: 2210.00878, to appear in J. Eur. Math. Soc.},
 	archivePrefix={arXiv},
 	primaryClass={math.GT},
 	url={https://arxiv.org/abs/2210.00878}, 
 }

@article {RobertWagnerAlexander,
 	AUTHOR = {Robert, Louis-Hadrien and Wagner, Emmanuel},
 	TITLE = {A quantum categorification of the {A}lexander polynomial},
 	JOURNAL = {Geom. Topol.},
 	FJOURNAL = {Geometry \& Topology},
 	VOLUME = {26},
 	YEAR = {2022},
 	NUMBER = {5},
 	PAGES = {1985--2064},
 	ISSN = {1465-3060,1364-0380},
 	MRCLASS = {57K16 (17B10 17B35 17B37 57R56)},
 	MRNUMBER = {4520301},
 	MRREVIEWER = {Naihong\ Hu},
 	DOI = {10.2140/gt.2022.26.1985},
 	URL = {https://doi.org/10.2140/gt.2022.26.1985},
 }

@article {KR2,
	AUTHOR = {Khovanov, Mikhail and Rozansky, Lev},
	TITLE = {Matrix factorizations and link homology. {II}},
	JOURNAL = {Geom. Topol.},
	FJOURNAL = {Geometry \& Topology},
	VOLUME = {12},
	YEAR = {2008},
	NUMBER = {3},
	PAGES = {1387--1425},
	ISSN = {1465-3060},
	MRCLASS = {57M27},
	MRNUMBER = {2421131},
	MRREVIEWER = {Stanislav Jabuka},
	DOI = {10.2140/gt.2008.12.1387},
	URL = {https://doi.org/10.2140/gt.2008.12.1387},
}

@article {KR1,
	AUTHOR = {Khovanov, Mikhail and Rozansky, Lev},
	TITLE = {Matrix factorizations and link homology},
	JOURNAL = {Fund. Math.},
	FJOURNAL = {Fundamenta Mathematicae},
	VOLUME = {199},
	YEAR = {2008},
	NUMBER = {1},
	PAGES = {1--91},
	ISSN = {0016-2736},
	MRCLASS = {57M25 (57M27)},
	MRNUMBER = {2391017},
	DOI = {10.4064/fm199-1-1},
	URL = {https://doi.org/10.4064/fm199-1-1},
}

@article {Khovanov_SoergeBimodules_KRhomology,
	AUTHOR = {Khovanov, Mikhail},
	TITLE = {Triply-graded link homology and {H}ochschild homology of
	{S}oergel bimodules},
	JOURNAL = {Internat. J. Math.},
	FJOURNAL = {International Journal of Mathematics},
	VOLUME = {18},
	YEAR = {2007},
	NUMBER = {8},
	PAGES = {869--885},
	ISSN = {0129-167X,1793-6519},
	MRCLASS = {57M27 (18G60)},
	MRNUMBER = {2339573},
	MRREVIEWER = {Sabin\ Cautis},
	DOI = {10.1142/S0129167X07004400},
	URL = {https://doi.org/10.1142/S0129167X07004400},
}

@article {Rasmussen,
	AUTHOR = {Rasmussen, Jacob},
	TITLE = {Some differentials on {K}hovanov-{R}ozansky homology},
	JOURNAL = {Geom. Topol.},
	FJOURNAL = {Geometry \& Topology},
	VOLUME = {19},
	YEAR = {2015},
	NUMBER = {6},
	PAGES = {3031--3104},
	ISSN = {1465-3060},
	MRCLASS = {57M27 (55T25)},
	MRNUMBER = {3447099},
	MRREVIEWER = {Matthew Hogancamp},
	DOI = {10.2140/gt.2015.19.3031},
	URL = {https://doi.org/10.2140/gt.2015.19.3031},
}

@article {Elias_Hogancamp_HOMFLYPThomologyTorusLinks,
	AUTHOR = {Elias, Ben and Hogancamp, Matthew},
	TITLE = {On the computation of torus link homology},
	JOURNAL = {Compos. Math.},
	FJOURNAL = {Compositio Mathematica},
	VOLUME = {155},
	YEAR = {2019},
	NUMBER = {1},
	PAGES = {164--205},
	ISSN = {0010-437X,1570-5846},
	MRCLASS = {57M27 (57M25)},
	MRNUMBER = {3880028},
	MRREVIEWER = {Mark\ Clifford\ Hughes},
	DOI = {10.1112/s0010437x18007571},
	URL = {https://doi.org/10.1112/s0010437x18007571},
}

@misc{HogancampMellit,
      title={Torus link homology}, 
      author={Matthew Hogancamp and Anton Mellit},
      year={2019},
      eprint={1909.00418},
      note={preprint, arXiv 1909.00418},
      archivePrefix={arXiv},
      primaryClass={math.GT},
      url={https://arxiv.org/abs/1909.00418}, 
}

@inproceedings {Rudolph_PositveisSQP,
	AUTHOR = {Rudolph, Lee},
	TITLE = {Positive links are strongly quasipositive},
	BOOKTITLE = {Proceedings of the {K}irbyfest ({B}erkeley, {CA}, 1998)},
	SERIES = {Geom. Topol. Monogr.},
	VOLUME = {2},
	PAGES = {555--562},
	PUBLISHER = {Geom. Topol. Publ., Coventry},
	YEAR = {1999},
	MRCLASS = {57M25},
	MRNUMBER = {1734423},
	DOI = {10.2140/gtm.1999.2.555},
	URL = {https://doi.org/10.2140/gtm.1999.2.555},
}

@article {Rudolph_QPandSliceness,
	AUTHOR = {Rudolph, Lee},
	TITLE = {Quasipositivity as an obstruction to sliceness},
	JOURNAL = {Bull. Amer. Math. Soc. (N.S.)},
	FJOURNAL = {American Mathematical Society. Bulletin. New Series},
	VOLUME = {29},
	YEAR = {1993},
	NUMBER = {1},
	PAGES = {51--59},
	ISSN = {0273-0979,1088-9485},
	MRCLASS = {57M25 (32S55)},
	MRNUMBER = {1193540},
	MRREVIEWER = {Charles\ Livingston},
	DOI = {10.1090/S0273-0979-1993-00397-5},
	URL = {https://doi.org/10.1090/S0273-0979-1993-00397-5},
}

@article{KMMS_Khovanov_pos_fib,
	author = {Kegel, Marc and Manikandan, Naageswaran and Mousseau, L\'eo and Silvero, Marithania},
	title={Khovanov homology of positive links and of {L}-space knots},
	year={2023},
	eprint={2304.13613},
	archivePrefix={arXiv},
	primaryClass={math.GT}
}

@book {Weibel,
    AUTHOR = {Weibel, Charles A.},
     TITLE = {An introduction to homological algebra},
    SERIES = {Cambridge Studies in Advanced Mathematics},
    VOLUME = {38},
 PUBLISHER = {Cambridge University Press, Cambridge},
      YEAR = {1994},
     PAGES = {xiv+450},
      ISBN = {0-521-43500-5; 0-521-55987-1},
   MRCLASS = {18-01 (16-01 17-01 20-01 55Uxx)},
  MRNUMBER = {1269324},
MRREVIEWER = {Kenneth\ A.\ Brown},
       DOI = {10.1017/CBO9781139644136},
       URL = {https://doi.org/10.1017/CBO9781139644136},
}

@article{borodziktruoel,
    AUTHOR = {Borodzik, M. and Truöl, P.},
     TITLE = {Non-complex cobordisms between quasipositive knots},
   JOURNAL = {J. Math. Pures Appl. (9)},
  FJOURNAL = {Journal de Math\'ematiques Pures et Appliqu\'ees. Neuvi\`eme S\'erie},
    VOLUME = {207},
      YEAR = {2026},
     PAGES = {Paper No. 103842, 11},
      ISSN = {0021-7824,1776-3371},
   MRCLASS = {57K10 (14H50 20F36 58K05)},
  MRNUMBER = {5013125},
MRREVIEWER = {K.\ Motegi},
}

@misc{truoel_sqp,
	author = {Truöl, P.},
	title = {Strongly quasipositive links are concordant to infinitely many strongly quasipositive links},
	year = {2022},
	eprint = {2210.06612},
	archiveprefix = {arXiv},
	primaryclass = {math.GT},
	note = {preprint, arXiv 2210.06612, To appear in Proc. Amer. Math. Soc. Ser.~B}
}

@book {IntroSoergel,
    AUTHOR = {Elias, Ben and Makisumi, Shotaro and Thiel, Ulrich and
              Williamson, Geordie},
     TITLE = {Introduction to {S}oergel bimodules},
    SERIES = {RSME Springer Series},
    VOLUME = {5},
 PUBLISHER = {Springer, Cham},
      YEAR = {[2020] \copyright 2020},
     PAGES = {xxv+588},
      ISBN = {978-3-030-48825-3; 978-3-030-48826-0},
   MRCLASS = {20C08 (17B10 18M30 20F55)},
  MRNUMBER = {4220642},
MRREVIEWER = {G\"otz\ Pfeiffer},
       DOI = {10.1007/978-3-030-48826-0},
       URL = {https://doi.org/10.1007/978-3-030-48826-0},
}

@article {ManolescuN,
    AUTHOR = {Manolescu, Ciprian and Neithalath, Ikshu},
     TITLE = {Skein lasagna modules for 2-handlebodies},
   JOURNAL = {J. Reine Angew. Math.},
  FJOURNAL = {Journal f\"ur die Reine und Angewandte Mathematik. [Crelle's
              Journal]},
    VOLUME = {788},
      YEAR = {2022},
     PAGES = {37--76},
      ISSN = {0075-4102,1435-5345},
   MRCLASS = {57K18},
  MRNUMBER = {4445546},
MRREVIEWER = {Daniel\ V.\ Mathews},
       DOI = {10.1515/crelle-2022-0021},
       URL = {https://doi.org/10.1515/crelle-2022-0021},
}

@article {Gilmore,
    AUTHOR = {Gilmore, Allison},
     TITLE = {Invariance and the knot {F}loer cube of resolutions},
   JOURNAL = {Quantum Topol.},
  FJOURNAL = {Quantum Topology},
    VOLUME = {7},
      YEAR = {2016},
    NUMBER = {1},
     PAGES = {107--183},
      ISSN = {1663-487X,1664-073X},
   MRCLASS = {57M27 (57R58 81V19)},
  MRNUMBER = {3459959},
MRREVIEWER = {Tirasan\ Khandhawit},
       DOI = {10.4171/QT/74},
       URL = {https://doi.org/10.4171/QT/74},
}

@misc{ChengHedden,
  author = {Cheng, Zhechi and Hedden, Matthew},
  title  = {Knot {F}loer homology of positive braids},
  year   = {2025},
  note   = {Preprint, arXiv:2504.13005},
}

@incollection {Stallings,
    AUTHOR = {Stallings, John},
     TITLE = {On fibering certain {$3$}-manifolds},
 BOOKTITLE = {Topology of 3-manifolds and related topics ({P}roc. {T}he
              {U}niv. of {G}eorgia {I}nstitute, 1961)},
     PAGES = {95--100},
 PUBLISHER = {Prentice-Hall, Inc., Englewood Cliffs, NJ},
      YEAR = {1961},
   MRCLASS = {54.78},
  MRNUMBER = {158375},
MRREVIEWER = {O.\ G.\ Harrold},
}

@article {OScontact,
    AUTHOR = {Ozsv\'ath, Peter and Szab\'o, Zolt\'an},
     TITLE = {Heegaard {F}loer homology and contact structures},
   JOURNAL = {Duke Math. J.},
  FJOURNAL = {Duke Mathematical Journal},
    VOLUME = {129},
      YEAR = {2005},
    NUMBER = {1},
     PAGES = {39--61},
      ISSN = {0012-7094,1547-7398},
   MRCLASS = {57R58 (57R17)},
  MRNUMBER = {2153455},
MRREVIEWER = {Vicente\ Mu\~noz},
       DOI = {10.1215/S0012-7094-04-12912-4},
       URL = {https://doi.org/10.1215/S0012-7094-04-12912-4},
}
\end{document}